\documentclass[11pt,reqno]{amsart}

\usepackage{amsmath,amssymb,amsthm}
\usepackage{fullpage}
\usepackage[colorlinks=true,allcolors=blue]{hyperref}
\usepackage[dvipsnames]{xcolor}
\usepackage{tcolorbox}
\usepackage{mathtools}
\usepackage{verbatim}
\usepackage{mathrsfs}
\usepackage{tikz}
\usepackage{tikz-cd}

\numberwithin{equation}{section}
\newtheorem{theorem}{Theorem}[section]

\newtheorem{lemma}[theorem]{Lemma}
\newtheorem{proposition}[theorem]{Proposition}
\newtheorem{corollary}[theorem]{Corollary}

\newtheorem{problem}[theorem]{Problem}

\theoremstyle{definition}
\newtheorem{definition}[theorem]{Definition}

\theoremstyle{remark}
\newtheorem*{remark}{Remark}

\newtheorem{example}{Example}

\newcommand{\C}{\mathbf{C}}

\newcommand{\E}{\mathbf{E}}

\newcommand{\Reach}{\operatorname{Reach}}

\newcommand\eps{\varepsilon}

\newcommand{\goodbf}[1]{\textbf{\textcolor{ForestGreen}{#1}}}
\newcommand{\badbf}[1]{\textbf{\textcolor{BrickRed}{#1}}}

\title{A motivated explanation of the negative solution to the invariant subspace problem}

\author{Terence Tao}
\email{tao@math.ucla.edu}

\begin{document}

\begin{abstract}
     We provide a motivated explanation of the recent negative solution to the invariant subspace problem, which constructs a bounded linear operator on a Hilbert space with no non-trivial closed invariant subspaces.  Our exposition focuses on the intuition and the strategic choices behind the construction.
\end{abstract}

\maketitle

\section{Introduction}

In this note, all Hilbert spaces $H$ are understood to be complex and separable, and we use $B(H)$ to denote the Banach algebra of bounded linear operators $T \colon H \to H$ on $H$, equipped with the operator norm $\|T\|$.  Define a \emph{shift} to be a pair $(H,T)$, where $H$ is a Hilbert space and $T \in B(H)$.

The purpose of this note is to provide a ``motivated explanation'' of the following recent (AI-generated) result:

\begin{theorem}[Negative solution to the invariant subspace problem]\label{main-thm}\cite{claude2026counterexample}  There exists a shift $(H,T)$ (of dimension larger than one) which has no non-trivial closed invariant subspaces $M$ (so that $M \neq \{0\}, H$).
\end{theorem}

\begin{remark}
One needs to require $H$ to have dimension larger than one to exclude trivial examples.  (Of course, the actual counterexample $H$ will be infinite dimensional.)  The problem is usually posed for complex Hilbert spaces, since over the reals there are trivial finite-dimensional counterexamples, such as a $2 \times 2$ rotation matrix; however, with some modifications the construction can also be made to work on infinite-dimensional real Hilbert spaces \cite{Badea2026b}.
\end{remark}

\subsection{Previous work}

This problem has been intensively studied over many decades; see for instance \cite{RadjaviRosenthal2003, ChalendarPartington2011, ChalendarPartington2025} for surveys, and \cite{Halmos1970} for an influential early discussion.  We briefly recall some of the best known partial results, both positive and negative, for Hilbert spaces and for the more general setting of Banach spaces.

On the positive side, von Neumann showed (in unpublished work) that compact operators on a Hilbert space always have a non-trivial closed invariant subspace; this was extended to compact operators on Banach spaces by Aronszajn and Smith \cite{AronszajnSmith1954}, and to polynomially compact operators on Hilbert spaces by Bernstein and Robinson \cite{BernsteinRobinson1966} (using nonstandard analysis).  Lomonosov \cite{Lomonosov1973} obtained a far-reaching generalization: any non-scalar operator on a Banach space that commutes with a non-zero compact operator has a non-trivial closed invariant (indeed, hyperinvariant) subspace.  Specific to Hilbert spaces, positive results were obtained for subnormal operators by Brown \cite{Brown1978}, and for contractions whose spectrum contains the unit circle by Brown, Chevreau, and Pearcy \cite{BrownChevreauPearcy1988}.  Argyros and Haydon \cite{ArgyrosHaydon2011} constructed an infinite-dimensional Banach space on which every bounded operator is a compact perturbation of a scalar multiple of the identity, and thus (by the Aronszajn--Smith theorem) has a non-trivial closed invariant subspace.  Argyros and Motakis \cite{ArgyrosMotakis2014} subsequently constructed a \emph{reflexive} hereditarily indecomposable Banach space $X_{\mathrm{ISP}}$ on which -- and on every infinite-dimensional closed subspace of which -- every bounded operator is the sum of a scalar multiple of the identity and a strictly singular operator, and therefore has a non-trivial closed invariant subspace; this gives a reflexive Banach space for which the invariant subspace problem has an affirmative answer, indeed hereditarily so.  In particular, reflexivity by itself does not force a counterexample; Theorem \ref{main-thm} shows that Hilbert space is nonetheless not of this benign type.

On the negative side, Enflo \cite{Enflo1987} (whose construction first circulated in the mid-1970s, though it appeared in print only in 1987) and Read \cite{Read1984} constructed bounded operators on Banach spaces with no non-trivial closed invariant subspaces.  Read subsequently produced such examples on the classical space $\ell^1$ \cite{Read1985}, operators on $\ell^1$ with no non-trivial closed invariant \emph{subsets} \cite{Read1988}, examples on $c_0$ and on other spaces with separable dual \cite{Read1989}, and quasinilpotent examples on $\ell^1$ \cite{Read1997}; Atzmon \cite{Atzmon1983} gave a counterexample on a nuclear Fr\'echet space.  However, all of these counterexamples lived on non-reflexive spaces, and the problem remained open for Hilbert spaces (and for reflexive Banach spaces more generally) prior to \cite{claude2026counterexample}.  There were some indications that the known positive methods would not suffice to resolve the Hilbert space problem; for instance, Hadwin, Nordgren, Radjavi, and Rosenthal \cite{HadwinNordgrenRadjaviRosenthal1980} exhibited Hilbert space operators to which Lomonosov's theorem does not apply.  In the other direction, Grivaux and Roginskaya \cite{GrivauxRoginskaya2008} adapted Read's constructions to the Hilbert space setting, obtaining operators with large sets of hypercyclic vectors, though not counterexamples to the invariant subspace problem (indeed, these operators were later shown to have non-trivial closed invariant subspaces \cite{GrivauxRoginskaya2013}, using the inequality of Lomonosov \cite{Lomonosov1991} discussed in Remark \ref{reach-lit} below).  We also note that this problem is somewhat notorious for generating various proposed solutions (either positive or negative).  For instance, two recent positive solutions were proposed in \cite{Enflo2023, Neville2023}, although the main claims there are incompatible with Theorem \ref{main-thm}.

The construction in \cite{claude2026counterexample} also drew on recent AI-generated mathematics.  As reported in \cite[\S 7]{claude2026counterexample}, it was inspired by a construction in an AI-generated manuscript of OpenAI on hyperinvariant subspaces \cite{OpenAI2026}, as summarized in the survey of Xie \cite[\S 9.4.3]{Xie2026} of OpenAI's October 2026 release of AI-generated mathematics.  The manuscript \cite{OpenAI2026} constructs a non-zero quasinilpotent operator $S$ on a Hilbert space with no non-trivial closed \emph{hyperinvariant} subspaces (that is, closed subspaces invariant under every operator commuting with $S$), thus giving a negative answer to the hyperinvariant subspace problem; $S$ is a direct integral, over the $2$-adic integers, of unicellular weighted shifts, coupled by a commuting ``backward intertwiner'' that moves the invariant subspaces of one fiber to those of the next.  Both constructions build an operator out of shift-like blocks, whose invariant subspaces form a chain.  However, the construction in \cite{OpenAI2026} separates these blocks using projections that commute with the operator, which is not possible for an operator with no non-trivial closed invariant subspaces; the construction in \cite{claude2026counterexample} instead couples copies of a block by small perturbations, chosen so that polynomials of the operator can still act almost independently on each copy.  We will see versions of both of these ideas in later sections.

Several follow-up works have appeared in the short time since \cite{claude2026counterexample} was released.  Expositions of the construction are given in \cite{Badea2026a, Nayak2026a}.  Badea \cite{Badea2026b} showed that the construction can be modified to produce counterexamples that are quasinilpotent and quasidiagonal, or that act on real Hilbert spaces.  Sendall \cite{Sendall2026} constructed, for each $m \geq 2$, quasinilpotent counterexamples $T$ that commute up to a primitive $m^{\mathrm{th}}$ root of unity with a unitary $U$ of order $m$.  Tomar \cite{Tomar2026}, assuming the result of \cite{claude2026counterexample}, realized various finite lattices (including finite chains with infinite-dimensional gaps, and the pentagon $N_5$) as lattices of closed invariant subspaces of operators on $\ell^2$.  Badea, Calderaro, Noor, and Viana Reis \cite{BadeaCalderaroNoorVianaReis2026} showed that if $Q$ is a counterexample with $\liminf_{d \to \infty} d^2 \|Q^d\|^{1/d} = 0$ (which can be arranged using the construction), then the operators $\lambda(I + wQ)$ with $\lambda$ non-real, $|\lambda| \geq 1$, and $w \neq 0$ have no non-trivial closed invariant \emph{convex} sets.  In the setting of von Neumann algebras, Chan \cite{Chan2026} used representations of the construction to obtain quasinilpotent operators that generate hyperfinite factors of types II$_\infty$ and III and have no non-trivial invariant projections in the factor, and Nayak \cite{Nayak2026b} independently obtained similar results starting instead from the construction in \cite{OpenAI2026}.  Finally, using a related mechanism in which a single polynomial approximates prescribed polynomials of a nilpotent operator on two disjoint copies of its space, Tradacete \cite{Tradacete2026} constructed a positive quasinilpotent operator on $L^2[0,1]$ with no non-trivial closed invariant subspaces, disproving a conjecture of Abramovich and Aliprantis.

\subsection{Format of the note}

Our exposition here was inspired by a recent reading\footnote{\url{https://www.youtube.com/watch?v=uMrZxpr8gWE}} of \cite{claude2026counterexample} by the author.

Our choice of format is somewhat unusual compared to traditional mathematical papers, and deserves more clarification.  The term ``motivated explanation'' was introduced recently in \cite{sanderson2026celebrate} to describe an exposition of a result in which the strategy, definitions, and steps are introduced in as natural and intuitive a fashion as possible, with a focus on obtaining a conceptual understanding of how the proof originated, while trying to minimize the number of ``rabbits pulled out of hats''.

Accordingly, in contrast to the five-page proof in \cite{claude2026counterexample}, we will not aim to ``sprint'' to the conclusion in this exposition; instead, we shall take a more leisurely ``stroll'' towards the goal, with some wrong turns and detours, and with a focus on the various key ``forks in the road'' where some decision on strategic direction has to be made.  In particular, we will highlight (in \goodbf{green boldface}) places where such a choice was made that advanced the argument towards the final goal of proving Theorem \ref{main-thm}.  There are enough such choices to be made that it becomes plausible in retrospect that such a solution to the invariant subspace problem was not found earlier, despite significant expert attention being devoted to the problem over many decades; however, as the author hopes the note will show, each individual choice is not completely unmotivated or ``magical'' in nature.  For pedagogical reasons, some ``wrong-turn'' choices will be discussed that end up not being part of the final streamlined path towards the solution, but which the author nevertheless found to be illuminating; such choices will be highlighted in \badbf{red boldface}.

Traditional papers focus primarily on rigorous proof, leaving informal discussion to motivational or overview sections.  In contrast, in this note we shall interleave rigor with informal ``hand-waving''.  So, while some lemmas and propositions will be proven during the initial sections of our ``stroll'', many details that are important to the final proof but not essential to understanding the core ingredients are largely suppressed in these sections, and only addressed in the final complete proof at the end of the note.  Readers who are only interested in a rigorous proof can of course consult the original paper \cite{claude2026counterexample}, as well as its accompanying Lean formalization.

Our final argument follows that in \cite{claude2026counterexample} closely, with some small technical simplifications (for instance, taking advantage of the Cayley--Hamilton theorem).  The path to that argument presented in this note is our reconstruction of a plausible route to the discovery of the construction in \cite{claude2026counterexample}, but we have no ability to verify whether the process by which this AI-generated proof was found actually resembles in any way the discussion presented here.

\subsection{AI Disclosure}

AI tools were used to generate the figures in this note, perform literature search and proofreading, and to autocomplete and format some text and references.  Aside from these uses, all the content of this note was generated by the author.

\subsection{Acknowledgments}

The author was supported by NSF grant DMS-2347850, a moonshot seed grant from the Laude Institute, and an expMath grant from DARPA.  We thank Kevin Beanland for a helpful reference.

\section{A fork in the road: believe in a positive or negative solution?}

As discussed in the introduction, there was no clear consensus as to the truth or falsity of the invariant subspace problem prior to \cite{claude2026counterexample}.  Thus, to settle the problem one way or another, there would be two broad approaches:
\begin{itemize}
     \item Try to establish the problem in the affirmative by analyzing the structure of arbitrary bounded linear operators, in the hope of being able to identify a non-trivial closed invariant subspace.
     \item Try to establish the problem in the negative by constructing a specific bounded linear operator that has no non-trivial closed invariant subspaces.
\end{itemize}

The two approaches involve fundamentally different mindsets and techniques; the former brings to mind structure theorems such as the spectral theorem, whereas the latter would involve clever constructions of counterexamples.  For many other problems, it is fruitful to pursue both directions simultaneously, as progress or failure in one direction can inform the other.

As discussed in the introduction, both positive and negative approaches to the problem have been pursued in the literature.  We will make the \goodbf{choice} to adopt the negative mindset from the outset, seeking a specific counterexample rather than attempting to analyze the structure of all possible operators.  However, there are some positive results that give some slightly helpful guidance:

\begin{itemize}
\item Thanks to the spectral theorem, a positive answer to the invariant subspace problem is guaranteed for normal operators.  This suggests that to locate counterexamples, one should focus on operators that are very far from being normal.
\item It was already known to von Neumann that the invariant subspace problem has a positive answer for compact operators.  Thus any putative counterexample should be expected to be far from compact.  In particular, it should not be constructed as limits (in the operator norm topology) of finite rank operators.
\item Thanks to the Jordan decomposition, a positive answer is known for finite dimensional spaces $H$.  So $H$ has to be infinite dimensional; but, as discussed later, one could still hope to construct an infinite-dimensional counterexample as a limit of finite-dimensional ``near-counterexamples''.
\end{itemize}

\section{A fork in the road: do we normalize the Hilbert space?}

All separable infinite-dimensional Hilbert spaces are isomorphic, and so one could without loss of generality \badbf{choose} to take $H$ to be a standard space such as $\ell^2(\mathbb{N})$, in which case one could interpret $T$ as an infinite matrix (of bounded operator norm).  However, this turns out to \emph{not} be a useful normalization to adopt for the construction, and we make the \goodbf{choice} to leave the space $H$ abstract for now, allowing it to naturally emerge from the construction.

As it turns out, the construction we will end up with will be explicit -- the inductive limit of a sequence of finite-dimensional spaces, each one embedded in the next -- but the natural coordinatization of $H$ that this construction gives is somewhat complicated, due to the slightly exotic nature of the embeddings we will use.  The final space $H$ does have an infinite tensor product description, somewhat reminiscent of the state space of an infinite quantum computer; see Remark \ref{limit-lit}.

\section{A fork in the road: focus on subspaces, or on reach between vectors?}

We need to find an (infinite-dimensional) shift $(H,T)$ that has no non-trivial closed invariant subspaces.  This looks somewhat daunting, as there are an enormous number of potential closed subspaces of $H$ to consider.  So we have to make a choice: do we try to develop tools to analyze arbitrary closed subspaces, or do we look for a reformulation that avoids mentioning such spaces?

We \goodbf{choose} to take the latter path, and make a standard reduction, replacing closed subspaces with pairs of vectors.  The question of ruling out invariance then transforms to that of establishing that one vector can ``reach'' another.

Let us explain this reduction in more detail.  Suppose for contradiction that $T$ had a non-trivial closed invariant subspace $M$.  Then $M$ has at least one non-zero vector $v$.  The entire orbit $v, Tv, T^2 v, \dots$ also lies in $M$; by linearity, any polynomial combination $p(T)v$ also lies in $M$, for $p$ in the polynomial ring $\C[z]$.  On the other hand, as $M$ is closed and nontrivial, there is at least one non-zero vector $w$ orthogonal to $M$.  We conclude that there exist non-zero vectors $v, w \in H$ such that $\langle p(T)v, w \rangle = 0$ for all polynomials $p$.

Conversely, if such non-zero vectors $v, w \in H$ exist, then one can build a non-trivial closed invariant subspace $M$ by taking the closure of $\{ p(T) v : p \in \C[z] \}$, which by construction is orthogonal to $w$ and thus not the full space.  So the existence of a closed invariant subspace is \emph{equivalent} to the existence of non-zero vectors $v, w \in H$ such that $\langle p(T)v, w \rangle = 0$ for all polynomials $p$.

Since we want to build a counterexample, we take contrapositives, and introduce the following definition.

\begin{definition}[Reach]\label{reach-def}
Let $(H,T)$ be a shift.  If $v,w \in H$, we say that $v$ can \emph{reach} $w$ via $T$ if there exists a polynomial $p \in \C[z]$ such that $\langle p(T)v, w \rangle \neq 0$.
\end{definition}

Obviously it is not possible for $v$ to reach $w$ if either of $v,w$ vanishes.  The invariant subspace problem can be viewed as a question as to whether this can be the only possible obstruction to reachability.  Indeed, by the above discussion, Theorem \ref{main-thm} is equivalent to

\begin{theorem}[Negative solution, equivalent form]\label{reach-thm}  There exists a shift $(H,T)$ (of dimension larger than one) such that for any non-zero $v, w \in H$, $v$ reaches $w$ via $T$.
\end{theorem}

So now we are trying to construct a shift $(H,T)$ that has some sort of ``global reachability'' property, in that any non-zero vector can reach any other non-zero vector.

\section{A fork in the road: direct or limiting constructions?}

We are trying to construct a shift $(H,T)$ with global reachability.  We know that this shift necessarily has to be infinite dimensional, because the invariant subspace problem has a positive answer in finite dimensions.

One could try to build an infinite-dimensional shift directly, for instance by using tools from partial differential equations, random walks on infinite graphs, function spaces of holomorphic functions, and the like.  Or, one could adopt a more ``finitary'' approach, in which one constructs an infinite-dimensional shift $(H,T)$ as a ``limit'' of finite-dimensional shifts $(H_n, T_n)$ that enjoy some sort of ``partial reachability'' properties.

We \goodbf{choose} to take the latter path, first building a sequence of finite-dimensional shifts $(H_n, T_n)$ with desirable properties, and only passing to the infinite limit $(H,T)$ at the end of the argument.  One can then anticipate a large part of the challenge being to pass to the limit rigorously and convert any partial reachability properties of the individual shifts $(H_n,T_n)$ to a global reachability property for the limiting shift $(H,T)$.

Let us set aside for now the question of what it might even mean for finite-dimensional shifts $(H_n,T_n)$ to ``converge'' to an infinite-dimensional limit $(H, T)$.  A natural objection to this strategy is that the notion of reach is not closed under limits:
the property of an expression such as $\langle p(T)v, w \rangle$ being non-zero is an open condition rather than a closed one.  So we will want to make the notion of reach more quantitative.  A first naive \badbf{choice} would be to study the quantity
$$ \sup \{ |\langle p(T)v, w \rangle| : p \in \C[z] \},$$
but this is not a useful quantity, because if $\langle p(T)v, w \rangle$ is non-zero for some $p$ then it can be made arbitrarily large by multiplying $p$ by a large scalar.  So we need to normalize the size of $p$.  In view of the Cauchy--Schwarz inequality
$$|\langle p(T)v, w \rangle| \leq \| p(T) \| \|v\| \| w \| $$
it is natural to normalize $\|p(T)\| \leq 1$.  We therefore \badbf{choose} the following quantitative version of the above quantity:

\begin{definition}[Quantitative reach]\label{quant-reach-def}
Let $(H,T)$ be a shift.  If $v,w \in H$, we define the \emph{reach} of $v$ to $w$ via $T$ by the formula
\begin{equation}\label{qreach-def}
     \Reach(H, T,v,w) \coloneqq \sup \{ |\langle p(T)v, w \rangle| : p \in \C[z], \|p(T)\| \leq 1 \}.
\end{equation}
\end{definition}

Equivalently, by homogeneity, $\Reach(H,T,v,w)$ is the smallest constant for which one has the bound
\begin{equation}\label{reach-hom}
|\langle p(T)v, w \rangle| \leq \Reach(H,T,v,w) \|p(T)\|
\end{equation}
for all polynomials $p \in \C[z]$.  In most cases the $H$ parameter can be inferred from context from the other three parameters $T,v,w$; but we choose to explicitly add it to the notation to reduce confusion, as we will frequently be dealing with multiple shifts associated to different Hilbert spaces.

\begin{remark} As the coloring scheme indicates, the \badbf{choice} to formulate the problem in terms of the reach quantity $\Reach(H,T,v,w)$ turns out to be slightly unsuitable for the final argument even after imposing the normalization $\|p(T)\| \leq 1$, but we postpone the discussion of how to modify this choice into a workable one until much later in the discussion.
\end{remark}

By construction and Cauchy--Schwarz, we have the trivial bounds
\begin{equation}\label{reach-triv}
0 \leq \Reach(H,T,v,w) \leq \| v \| \| w \|
\end{equation}
and $\Reach(H,T,v,w)$ is positive if and only if $v$ can reach $w$ via $T$.  Also, we easily verify the homogeneity property
$$\Reach(H,T,\lambda v, \nu w) = |\lambda| |\nu| \Reach(H,T,v,w)$$
for any $\lambda, \nu \in \C$, so it is easy to renormalize $v,w$, if they are non-zero, to be of unit norm.  So we can reformulate Theorem \ref{main-thm} or Theorem \ref{reach-thm} once more:

\begin{theorem}[Negative solution, quantitative form]\label{reach-quant-thm}  There exists a shift $(H,T)$ of dimension greater than one such that $\Reach(H,T,v,w) > 0$ for all unit vectors $v, w \in H$.
\end{theorem}

\begin{remark} It is easy to verify the duality relation
     $$ \Reach(H,T,v,w) = \Reach(H,T^*,w,v),$$
since one has $\langle p(T) v, w \rangle = \overline{\langle \overline{p}(T^*) w, v \rangle}$ for any $p \in \C[z]$.  This relationship will not be utilized here, as there will be no need to interchange the roles of $v$ and $w$ anywhere in the argument. However, it helps explain why we will treat $v$ and $w$ on a roughly symmetric footing in the rest of this note.
\end{remark}

\begin{remark}\label{reach-lit}  The reduction from invariant subspaces to pairs of vectors is standard.  In the Banach space literature it usually appears in the equivalent form that $T$ has no non-trivial closed invariant subspace if and only if every non-zero vector is cyclic for $T$.  The known counterexamples in that setting \cite{Enflo1987, Beauzamy1985, Read1984, GrivauxRoginskaya2014} establish this by showing that a fixed vector $g_0$ can be approximated to arbitrary accuracy by vectors of the form $p(T)x$ for any non-zero $x$, with the polynomials $p$ normalized by the sum of the absolute values of their coefficients, rather than by the operator norm $\|p(T)\|$ as in Definition \ref{quant-reach-def}.  The quantity $\Reach(H,T,v,w)$ introduced there is closely related to the ``Brown technique'' for producing invariant subspaces \cite{Brown1978, BrownChevreauPearcy1988, BercoviciFoiasPearcy1985}.  If $\mathcal{A}_T$ denotes the dual algebra generated by $T$ (the weak-* closure of the polynomials in $T$), with predual $Q_T$, and $[v \otimes w] \in Q_T$ denotes the functional $A \mapsto \langle Av, w \rangle$ on $\mathcal{A}_T$, then $\Reach(H,T,v,w) \leq \|[v \otimes w]\|_{Q_T}$, with equality when the operators $p(T)$ with $\|p(T)\| \leq 1$ are weak-* dense in the unit ball of $\mathcal{A}_T$; in particular, the reach of $v$ to $w$ vanishes if and only if $[v \otimes w] = 0$.  The Brown technique produces invariant subspaces by finding $v,w$ with $[v \otimes w] = [C_\lambda]$, the evaluation functional at a point $\lambda$, so that $\langle p(T) v, w \rangle = p(\lambda)$ for all polynomials $p$; then $(T-\lambda)v$ cannot reach $w$.  See also Lomonosov's extension of Burnside's theorem \cite{Lomonosov1991}, which (in the Hilbert space setting) asserts that for any weakly closed subalgebra $\mathcal{A}$ of $B(H)$ other than $B(H)$ itself, there exist non-zero $v, w \in H$ such that $|\langle Av, w \rangle| \leq \|A\|_e$ for all $A \in \mathcal{A}$, where $\|A\|_e$ denotes the essential norm (the distance from $A$ to the compact operators).  Applying this to the weakly closed algebra generated by $T$ (which is commutative, hence proper when $\dim H > 1$), one sees that \emph{every} shift $(H,T)$ admits non-zero $v,w$ with $|\langle p(T) v, w \rangle| \leq \|p(T)\|_e$ for all polynomials $p$.  Thus in any counterexample, the reach of such a $v$ to $w$ can only be witnessed by polynomials $p(T)$ that stay far from the compact operators.  This is the mechanism by which the Read-type operators of \cite{GrivauxRoginskaya2008}, which satisfy $\sup_n \|T^n\|_e < \infty$, were shown in \cite{GrivauxRoginskaya2013} to have non-trivial closed invariant subspaces.

In \cite[\S 3.8]{Tao2013}, the author used the same reduction to pairs of unit vectors $v,w$ with $\langle T^n v, w \rangle = 0$ for all $n$, and then used compactness arguments to obtain an equivalent finitary formulation of the (conjectured positive answer to the) invariant subspace problem, in which one seeks localized unit vectors $v,w$ in a finite-dimensional space whose pairings $\langle T^n v, w \rangle$ are small for a long range of $n$.  By Theorem \ref{main-thm}, this finitary formulation must fail in general; the analysis in this note can be viewed as an exploration of the opposite, ``reachability'' side of that formulation.  (Here one uses that every contraction on $\ell^2(\mathbb{N})$ obeys the ``$F$-tightness'' condition of \cite[\S 3.8.1]{Tao2013} for some growth function $F$.)  However, the simpler special cases considered in \cite[\S 3.8.3]{Tao2013} restrict to contractions that are tridiagonal with respect to the standard basis of $\ell^2(\mathbb{N})$.  Refuting them would require a counterexample unitarily equivalent to such a tridiagonal contraction; and refuting the weaker of the two special cases would additionally require a uniform lower bound on $\max_{0 \leq n \leq F(N)} |\langle T^n v, w \rangle|$ for unit vectors $v,w$ localized to the first $N$ coordinates, which is a reach estimate in which polynomials are normalized by their degree and the size of their coefficients rather than by $\|p(T)\|$.  The Hilbert space constructed in \cite{claude2026counterexample} has no evident identification with $\ell^2(\mathbb{N})$ that makes $T$ tridiagonal, and it is not clear to the author whether these special cases remain open.
\end{remark}

\section{A fork in the road: soft or hard analysis?}

We are trying to prove inequalities of the form $\Reach(H,T,v,w) > 0$ for suitably chosen $H,T$ and arbitrary unit vectors $v,w$.  Broadly speaking, there are two types of approaches to prove inequalities: \emph{quantitative} approaches, which focus on deploying ``hard'' estimates to obtain specific dependencies on parameters (e.g., polynomial, exponential, linear, or logarithmic dependencies), and \emph{qualitative} approaches, which utilize ``soft'' methods (such as compactness arguments) to obtain bounds for which no specific dependencies on parameters are provided.  \emph{A priori}, either approach is plausible for this problem; but we need to pick one, as it is often difficult to combine both quantitative and qualitative methods effectively within the same proof.

We \goodbf{choose} the qualitative path.  As it turns out, there will be very few ``hard'' estimates in the entire proof (excluding extremely basic tools such as the Cauchy--Schwarz inequality or Chebyshev's inequality); instead we will rely frequently on compactness arguments.  This gives very weak bounds on the quantities we are trying to control, so to compensate for this we will rely on an infinite sequence of small parameters
$$ \eps_1 > \eps_2 > \dots > 0,$$
with the role of each small parameter $\eps_n$ being to overcome all the (qualitative) losses coming from all previous parameters $\eps_1,\dots,\eps_{n-1}$.  Thus, we will select parameters in the following order:
\begin{itemize}
\item First, we select a sufficiently small parameter $\eps_1 > 0$.
\item Then, we select $\eps_2>0$ that is sufficiently small relative to $\eps_1$.
\item Then, we select $\eps_3>0$ that is sufficiently small relative to $\eps_1$ and $\eps_2$.
\item Etc.
\end{itemize}
The finite shifts $(H_n,T_n)$ will be constructed using the first $n$ small parameters $\eps_1,\dots,\eps_n$, which we will collectively refer to as $\eps_{\leq n}$ (or $\eps_{<n+1}$); once the shift $(H_n,T_n)$ is constructed, the next shift $(H_{n+1},T_{n+1})$ will be built from the preceding shift $(H_n,T_n)$ using the additional parameter $\eps_{n+1}$.  As it turns out, the dimension of $(H_{n+1},T_{n+1})$ will grow inversely with this parameter $\eps_{n+1}$, but thanks to the infinite number of dimensions available (cf., ``Hilbert's hotel''), we will have the freedom to make each $\eps_{n+1}$ as small as we need to make the argument work, and still obtain a usable infinite shift $(H,T)$ at the end of the argument.

We use the asymptotic notation $X \ll Y$, $Y \gg X$, or $X = O(Y)$ to denote a bound of the form $|X| \leq C
Y$ for some constant $C$, and use subscripts to denote dependence of the implied constant $C$ on parameters; for instance, $|a_0| \ll_T 1$ denotes a bound of the form $|a_0| \leq C_T$ for some constant $C_T$ depending on $T$.

The analysis will frequently involve error terms such as $O_{\eps_{<n}}(\eps_n)$: errors that depend linearly on one of the small parameters $\eps_n$, but with constants that depend (often in some extremely uncontrolled qualitative sense) on the previous parameters $\eps_{<n} = (\eps_1, \dots, \eps_{n-1})$.  But, due to the order in which these parameters were selected, such errors can still be made arbitrarily small by appropriate choice of parameters.  In particular, it is possible to make infinite series of the shape
$$ \sum_{n=1}^\infty O_{\eps_{<n}}(\eps_n)$$
to converge as rapidly as one desires by choosing the $\eps_n$ appropriately.  In a similar vein, one can obtain bounds of the shape
$$ \sum_{N \geq n} O_{\eps_{<N}}(\eps_N) \ll_{\eps_{<n}} \eps_n$$
for any $n$, if the $\eps_N$ decay rapidly enough.

\section{Exploring the continuity properties of reach}

Now that we have reformulated the problem in terms of the reach $\Reach(H,T,v,w)$, it becomes natural to investigate the basic properties of reach, to understand it better.  Given that we have a tentative plan to build the shift $(H,T)$ as the ``limit'' of some other shifts $(H_n,T_n)$, one obvious category of such basic properties worth assembling would be the \emph{continuity} properties of this reach expression in the various parameters $H, T, v, w$.

The first easy observation is that this quantity is continuous (in fact locally Lipschitz continuous) in $v,w$.  For instance, if $v,v',w \in H$, then by Cauchy--Schwarz one has
$$ |\langle p(T)v, w \rangle - \langle p(T)v', w \rangle| \leq \|v-v'\| \|w\|$$
whenever $\|p(T)\| \leq 1$, and hence by the triangle inequality
\begin{equation}\label{reach-1}
      |\Reach(H,T,v,w) - \Reach(H,T,v',w)| \leq \|v-v'\| \|w\|.
\end{equation}
Similarly, one has
\begin{equation}\label{reach-2}
     |\Reach(H,T,v,w) - \Reach(H,T,v,w')| \leq \|v\| \|w-w'\|
\end{equation}
for all $v,w,w' \in H$.

Next, we would like to understand continuity in $T$.  Suppose one has two operators $T, T' \colon H \to H$, two vectors $v,w \in H$, and a polynomial $p$, normalized so that $\|p(T)\| \leq 1$.  By Cauchy--Schwarz we have
\begin{equation}\label{ptw}
|\langle p(T)v, w \rangle - \langle p(T')v, w \rangle| \leq \|p(T) - p(T') \| \|v\| \|w\|.
\end{equation}
So it becomes of interest to control the quantity $\|p(T) - p(T') \|$, for instance in terms of $\|T-T'\|$.  However, we now run into a problem, in that we don't have good control on the polynomial $p$, except via the sole hypothesis that $\|p(T)\| \leq 1$.

Without any further hypotheses on the shift $(H,T)$, there is not much more we can do here.  But, in anticipation of applying this theory to finite-dimensional examples $(H_n,T_n)$, let us suppose that the shift $(H,T)$ has a \emph{minimal polynomial} $q$, that is to say a monic polynomial $q$ of some degree $d \geq 1$ such that $q(T) = 0$, with $d$ minimal among all such polynomials.  Such minimal polynomials exist automatically when $H$ is finite dimensional, but also exist in some infinite-dimensional settings, for instance if $T$ is nilpotent, though one would not expect minimal polynomials to exist in general.

The point of introducing minimal polynomials is that when one is studying the reach \eqref{qreach-def}, we may assume without loss of generality that $p$ is reduced to have degree less than the degree $d$ of the minimal polynomial, thus $p$ takes the form
$$ p(T) = \sum_{j=0}^{d-1} a_j T^j$$
for some coefficients $a_0,\dots,a_{d-1}$.  The point now is that the supremum in \eqref{qreach-def} is now effectively over the finite dimensional set
$$ \left\{ (a_0,\dots,a_{d-1}): \left\| \sum_{j=0}^{d-1} a_j T^j \right\| \leq 1 \right\} \subset \C^d.$$
A key point here is that the minimality of $q$ ensures that the operators $1, T, \dots, T^{d-1}$ are linearly independent, which in turn guarantees that the above set is bounded.  (One way to see this is to observe from compactness that $\| \sum_{j=0}^{d-1} a_j T^j \| $ is bounded from below on the unit sphere of $\C^d$, and then use homogeneity.)  So we have coefficient bounds
\begin{equation}\label{coeff-bound}
 |a_0|, \dots, |a_{d-1}| \ll_T 1
\end{equation}
on this set.

Given any other bounded linear operator $T' \colon H \to H$, we can use the standard telescoping identity
$$ T^j - (T')^j = \sum_{k=0}^{j-1} T^k (T-T') (T')^{j-1-k}$$
for any $j \geq 0$, together with the triangle inequality, to obtain a bound of the form
$$ \| T^j - (T')^j \| \ll_{j, A, T} \| T - T' \|$$
whenever $A$ is an upper bound for the operator norm of $T'$; summing using \eqref{coeff-bound} we conclude that
\begin{equation}\label{ptt}
 \| p(T) - p(T') \| \ll_{A, T} \| T - T' \|
\end{equation}
whenever $p$ is a polynomial of degree less than $d$ with $\|p(T)\| \leq 1$.  In particular,
$$ \|p(T')\| \leq 1 + O_{A,T}(\| T - T' \|)$$
and hence by \eqref{reach-hom}
$$ |\langle p(T') v, w \rangle| \leq (1 + O_{A,T}(\| T - T' \|)) \Reach(H, T', v, w).$$
Using \eqref{ptt}, the triangle inequality, and Cauchy--Schwarz, we conclude that
$$ |\langle p(T) v, w \rangle| \leq (1 + O_{A,T}(\| T - T' \|)) \Reach(H, T', v, w)
+ O_{A,T}(\| T - T' \| \|v\| \|w\|).$$
Taking suprema over $p$, we conclude  a lower semicontinuity type property in $T$, assuming the existence of a minimal polynomial:

\begin{lemma}[Lower semi-continuity]\label{lsc}  Let $(H,T)$ be a shift with a minimal polynomial, and let $v,w \in H$.  Then if $T' \colon H \to H$ is a bounded linear operator with $\|T'\| \leq A$, then
$$ (1 + O_{A,T}(\| T - T' \|)) \Reach(H,T',v,w) \geq \Reach(H,T,v,w) - O_{A,T}(\|T-T'\| \|v\| \|w\|) $$
and hence
$$ \Reach(H,T',v,w) \geq \Reach(H,T,v,w) - O_{T}(\|T-T'\| \|v\| \|w\|)$$
(note from \eqref{reach-triv} that this bound is trivial unless $\|T-T'\|$ is small compared with $T$, in which case one can take $A = \|T\|+1$ in the preceding bound).
\end{lemma}

Thus, any lower bound on the reach of $T$ can be perturbed to give lower bounds on the reach of nearby operators $T'$, provided that $T$ has a minimal polynomial.

\begin{remark}\label{reach-perturb} We do not have matching upper semi-continuity; much as a small addition to a graph can dramatically increase its connectivity properties, a small perturbation to a shift $T$ can dramatically increase the reach.  For instance, take $H = \C^2$ and consider the two matrices
$$ T_0 = \begin{pmatrix} 1 & 0 \\ 0 & 1 \end{pmatrix}, \quad T_\eps = \begin{pmatrix} 1 & 0 \\ \eps & 1 \end{pmatrix}$$
and vectors $v = (1,0)$, $w = (0,1)$.  Then $\Reach(H, T_0, v, w) = 0$, but
$\Reach(H, T_\eps, v, w) = 1$ for any $\eps > 0$, as one can use the polynomial $\frac{1}{\eps} (T_\eps - 1)$ (which has operator norm $1$ regardless of the value of $\eps$) to allow $v$ to reach $w$.  This ability to use arbitrarily small perturbations to significantly increase reach will be useful later in the argument; indeed, in retrospect this discontinuous behavior of reach was a hint that counterexamples to the invariant subspace problem would be feasible.
\end{remark}

\begin{remark}
The astute reader will have noticed that while we have provided some continuity properties in the parameters $T,v,w$, we have so far failed to provide any continuity properties in the parameter $H$.  This is indeed a serious omission, and resolving it will be important in later stages of the argument; we will return to this point in Section \ref{ninth-sec}.
\end{remark}

\section{A fork in the road: what kind of finite-dimensional shifts to use?}

We need to construct finite-dimensional shifts $(H_n,T_n)$ with good reachability properties. The Jordan decomposition identifies several types of shifts one could experiment with, ranging from diagonalizable shifts (that become diagonal matrices) in a suitable basis, to Jordan blocks, which are combinations of a nilpotent matrix and the identity matrix.  In particular, we have a choice to make: should our shifts resemble diagonal matrices or nilpotent matrices more?

To build more intuition, it is useful to analyze $\Reach(H,T,v,w)$ for the quintessential examples of these two types of matrices.

\begin{example}[Diagonal matrix]\label{diag-ex}  Consider the diagonal shift
$$ (H,T) = \left( \C^d, \operatorname{diag}(\lambda_1,\dots,\lambda_d) \right) $$
where $\lambda_1,\dots,\lambda_d$ are distinct complex numbers.  Then (by Lagrange interpolation) any other diagonal operator $\operatorname{diag}(a_1,\dots,a_d)$ is of the form $p(T)$ for some polynomial $p$, and has operator norm $\sup_{1 \leq j \leq d} |a_j|$.  From this, one can easily verify that
$$ \Reach(H,T, v, w) = \sum_{j=1}^d |v_j| |w_j|$$
for any $v = (v_1,\dots,v_d)$, $w = (w_1,\dots,w_d)$.  Thus we have $\Reach(H,T,v,w) > 0$ precisely when $v$ and $w$ have overlapping support, thus there exists an index $j$ such that $v_j$ and $w_j$ are both non-zero.
\end{example}

\begin{example}[Right shift]\label{shift-right}  Consider the shift where $H = \C^d$ and $T$ is the right shift operator
$$ T \colon (x_1,\dots,x_d) \mapsto (0, x_1, \dots, x_{d-1}). $$
Suppose that $v = (v_1,\dots,v_d)$ and $w = (w_1,\dots,w_d)$ are such that $v_1 \neq 0$ and $w_d \neq 0$.  Then
$$ \langle T^{d-1} v, w \rangle = v_1 \overline{w_d} \neq 0$$
and so $\Reach(H,T,v,w) > 0$.  More generally, if $v_i \neq 0$ and $w_j \neq 0$ for some $1 \leq i \leq j \leq d$, then $\Reach(H,T,v,w) > 0$, because we can shift $v$ by $T$ until the supports of $v$ and $w$ overlap in exactly one element (after first replacing $i$ with the first index in the support of $v$, and $j$ with the last index in the support of $w$).
\end{example}

From these two examples we see that the right shift has better reachability properties than the diagonal operator: to get reachability in the latter case one needs an element of the support of $v$ to coincide with an element of the support of $w$, but in the former case it is enough for an element of the support of $v$ to appear to \emph{the left} of an element of the support of $w$.  Accordingly, we make the \goodbf{choice} to design the shifts $(H_n,T_n)$ to resemble the right shift example more than the diagonal matrix example.  This is consistent with our knowledge that the invariant subspace problem has a positive answer for normal operators.  Admittedly it also has a positive answer for nilpotent operators as well; but nilpotent operators are more unstable than normal operators; for instance they tend to have significantly larger pseudospectrum.  So it is more likely to be able to perturb a nilpotent operator to a counterexample than it would be to perturb a normal one.  As one further piece of evidence supporting the choice to favor nilpotent shifts, observe that the diagonal shift in Example \ref{diag-ex} has $2^d$ invariant spaces, whereas the right shift in Example \ref{shift-right} has only $d+1$ invariant spaces.

The right shift operator in Example \ref{shift-right} corresponds to a single (transposed) Jordan block
\begin{equation}\label{jblock}
\begin{pmatrix}
0 & 0 & \dots & 0 & 0 & 0 \\
1 & 0 & \dots & 0 & 0 & 0 \\
\vdots & \vdots & \ddots & \vdots & \vdots & \vdots \\
0 & 0 & \dots & 1 & 0 & 0\\
0 & 0 & \dots & 0 & 1 & 0
\end{pmatrix}.
\end{equation}
This block is nilpotent: $T^d = 0$.  The first basis vector $e = (1,0,\dots,0)$ is cyclic for this shift, in the sense that the orbit $e, Te, \dots, T^{d-1} e$ forms a basis for $H$.  Inspired by this basic example, we will take our initial shifts $(H_n,T_n,e_n)$ to similarly be nilpotent Jordan blocks, or \emph{blocks} for short.  More specifically:

\begin{definition}[Block]  A block is a triple $(H, T, e)$, where $(H,T)$ is a finite dimensional shift of some dimension $d \geq 1$, $T^d=0$, and $e, Te, \dots, T^{d-1} e$ forms a basis for $H$.
\end{definition}

\begin{example}\label{right}  The right shift in Example \ref{shift-right} forms a block with $e = (1,0,\dots,0)$.
\end{example}

A block $(H,T,e)$ is completely described by the orbit $e, T e, \dots, T^{d-1} e$ of the cyclic vector $e$, where $d$ is the dimension of $H$.  We can therefore express a block $(H,T,e)$ in the notation
\begin{equation}\label{shift-block}
 e \mapsto Te \mapsto \dots \mapsto T^{d-1} e \mapsto 0.
\end{equation}
For instance, the right shift becomes
$$ e_1 \mapsto e_2 \mapsto \dots \mapsto e_d \mapsto 0$$
where $e_1,\dots,e_d$ is the standard basis of $\C^d$.

From the discussion of the right shift example, we expect that a vector $v$ will reach another vector $w$ via a block $(H,T,e)$ if $v$ has some non-trivial presence in the left components, and $w$ has some non-trivial presence in the right components.  We \badbf{choose} one formulation of this principle, that gives reachability as long as two non-vanishing conditions are satisfied:

\begin{definition}[Left/right pair]\label{left-right}  Let $(H,T,e)$ be a block of some dimension $d$.  A \emph{left/right pair} for this block is a pair of linear operators $V^- \colon H \to H_-$, $V^+ \colon H \to H_+$ to some other Hilbert spaces $H_+$, $H_-$ such that $V^-$ annihilates $\mathrm{span}(T^j e, \dots, T^{d-1} e)$ and $V^+$ annihilates $\mathrm{span}(T^j e, \dots, T^{d-1} e)^\perp$ for some $0 \leq j \leq d$.  Equivalently, we have the inclusions
\begin{equation}\label{perpy}
\ker(V^+)^\perp \subset \mathrm{span}(T^j e, \dots, T^{d-1} e) \subset \ker(V^-) \end{equation}
for some $0 \leq j \leq d$.
\end{definition}

As the coloring scheme indicates, this particular \badbf{choice} will need to be adjusted later in the argument; but we will return to this point later.

\begin{example}\label{pair}  If we take $(H,T,e)$ to be the right shift (Example \ref{right}), the projection maps
\begin{align*}
V^-(x_1,\dots,x_d) &\coloneqq (x_1,\dots, x_i) \in \C^i \\
V^+(x_1,\dots,x_d) &\coloneqq (x_j,\dots, x_d) \in \C^{d-j+1}
\end{align*}
will be a left/right pair if $1 \leq i < j \leq d$.
\end{example}

\begin{lemma}[Block reachability]\label{block-reach}  Let $(H,T,e)$ be a block of some dimension $d$.  Let $V^- \colon H \to H_-$ and $V^+ \colon H \to H_+$ be a left/right pair.  Then one has $\Reach(H,T, v, w) > 0$ whenever $V^- v \neq 0$ and $V^+ w \neq 0$.
\end{lemma}

\begin{proof}  Write $v = \sum_{i=0}^{d-1} v_i T^i e$ and $w = \sum_{i=0}^{d-1} w_i T^i e$.  Let $i_0$ be the first index for which $v_{i_0}$ is non-zero.  Since $V^-$ annihilates $\mathrm{span}(T^j e, \dots, T^{d-1} e)$ but not $v$ for a suitable $j$, we have $i_0 < j$.  We conclude (from Gaussian elimination) that the space $\{ p(T) v : p \in \C[z] \}$ is precisely the span of $T^{i_0} e, T^{i_0+1} e, \dots, T^{d-1} e$.  If for contradiction $\Reach(H,T,v,w) = 0$, then $w$ is orthogonal to this space, and thus annihilated by $V^+$ by construction, giving the required contradiction.
\end{proof}

\begin{remark}  The observant reader may note that there is a little bit of room here, in that one could have $V^+$ annihilate $\mathrm{span}(T^{j-1} e, \dots, T^{d-1} e)^\perp$ instead of $\mathrm{span}(T^j e, \dots, T^{d-1} e)^\perp$ and still obtain the conclusion of Lemma \ref{block-reach}.  Another way to exploit this room is to add the additional property that the polynomial $p(z)$ implicitly constructed in the proof is a multiple of $z$.  Later on in the argument, we will actually need $p$ to be divisible by $z^2$ in order to establish a key approximation property, which will require us to strengthen the left/right property slightly; we return to this point later.
\end{remark}

Since $\Reach(H,T,v,w)$ is continuous in $v,w$, we can make this lower bound uniform once we make the conditions on $v,w$ compact.  In particular,

\begin{corollary}[Uniform block reachability]\label{cor-reach}  Let $(H,T,e)$ be a block with a left/right pair $V^-, V^+$.  Then one has
     $\Reach(H,T, v, w) \gg_{T, V^-, V^+, C, c} 1$
whenever $C, c > 0$ and $v,w \in H$ with $\| v\|, \|w\| \leq C$ and $\|V^- v\|, \|V^+ w\| \geq c$.
\end{corollary}

The promising thing about this corollary is that the conditions $\| v\|, \|w\| \leq C$ and $\|V^- v\|, \|V^+ w\| \geq c$ look quite stable with respect to reasonably large perturbations in $v, w$.

\begin{remark}\label{block-lit}  Blocks are the simplest examples of \emph{unicellular} operators, that is to say operators whose lattice of closed invariant subspaces is totally ordered: for a block $(H,T,e)$ of dimension $d$, the invariant subspaces are precisely the ranges $\mathrm{span}(T^j e, \dots, T^{d-1} e)$ of the powers $T^j$, $0 \leq j \leq d$.  Unicellular operators, and in particular unicellular weighted shifts, have a long history in operator theory, going back at least to Donoghue \cite{Donoghue1957}; see for instance \cite{Domar1981, Grabiner1982}.  The observation underlying Lemma \ref{block-reach}, that the polynomial orbit $\{ p(T)v: p \in \C[z]\}$ of a vector $v$ in a block is the span of the basis vectors $T^j e$ beginning at the first non-vanishing coefficient of $v$, is a basic property of the truncated forward shifts $e_0 \mapsto e_1 \mapsto \dots \mapsto e_\xi \mapsto 0$, which also appear as auxiliary objects in the Read-type constructions; see e.g. \cite[\S\S 3--4]{GrivauxRoginskaya2014}.  An ``orbit'' analogue of unicellularity also appears in the Hilbert space adaptation of Read's constructions by Grivaux and Roginskaya \cite{GrivauxRoginskaya2008}, who constructed operators whose orbit closures are totally ordered by inclusion.
\end{remark}

\section{A fork in the road: what kind of limits to use?}

We have the vague plan to construct our final infinite-dimensional shift $(H,T)$ as some sort of limit of finite-dimensional shifts $(H_n, T_n)$.  To do this, we have to clarify in what sense such a limit will be taken.

The first step is to work out how to build the infinite-dimensional Hilbert space $H$ from the finite dimensional ones $H_n$.  There are several possibilities here, including inductive limits, direct sums, tensor products, ultraproducts, or operator-algebraic constructions, such as the notion of $*$-convergence in free probability.  \emph{A priori} there does not seem to be a clear choice to take here; the path \goodbf{chosen} in \cite{claude2026counterexample} is that of an \emph{inductive limit} (or direct limit), which we now review.

If we have isometric embeddings
\begin{equation}\label{hiso}
 H_1 \stackrel{\iota_1}{\hookrightarrow} H_2 \stackrel{\iota_2}{\hookrightarrow} H_3 \stackrel{\iota_3}{\hookrightarrow} \dots
\end{equation}
then, by abuse of notation, we can think of each $H_n$ as a subspace of $H_{n+1}$, all with compatible inner product structures; then the union $\bigcup_{n=1}^\infty H_n$ is an inner product space, whose closure $H$ is then a separable Hilbert space, which will be infinite dimensional if the dimension of the $H_n$ goes to infinity.  We refer to $H$ as the inductive limit of the $H_n$ using the embeddings \eqref{hiso}.

Now we have to decide how to construct the limiting shift operator $T$.  A first decision to make is to specify the topology in which the limit will converge.  One natural \badbf{choice} here is that of a weak limit, in the sense that
$$ \lim_{n \to \infty} \langle T_n v, w \rangle = \langle T v, w \rangle $$
for all $v,w \in \bigcup_{n=1}^\infty H_n$ (note that the left-hand inner product is well-defined for $n$ sufficiently large depending on $v,w$).  If the $T_n$ are uniformly bounded in operator norm, and if the above limits exist for all $v,w \in \bigcup_{n=1}^\infty H_n$, then the existence (and uniqueness) of the limiting operator $T$ follows from the Riesz representation theorem for Hilbert spaces.

\begin{example} If we view $H = \ell^2(\mathbb{N})$ as the inductive limit of $H_n = \ell^2(\{1,\dots,n\})$ in the obvious fashion, then any operator $T \in B(H)$, viewed as an infinite matrix, is the weak limit of the operators $T_n$ associated to the upper left $n \times n$ submatrices of that matrix.
\end{example}

On the other hand, in order to use continuity properties such as Lemma \ref{lsc}, weak convergence is insufficient; we would like to see the $T_n$ to converge to $T$ in a stronger sense.  There are many options here, but in view of Lemma \ref{lsc}, it is natural to \goodbf{choose} the path of demanding convergence
``in operator norm''.

However, there is a problem with even \emph{defining} convergence in operator norm here, namely that the operators $T_n \in B(H_n)$ and $T \in B(H)$ do not act on the same Hilbert space.  So we need to make yet another choice: how do we extend an operator on the small space $H_n$ to be an operator on the large space $H$?

One obvious, and canonical, \badbf{choice} here is to extend the $T_n$ ``by zero'' from $H_n$ to $H$, by replacing $T_n$ with $\pi_n^* T_n \pi_n \in B(H)$, where $\pi_n \colon H \to H_n$ is the orthogonal projection.  But we know this will not work: if $T$ were the operator norm limit of the finite rank operators $\pi_n^* T_n \pi_n$, then $T$ would be compact, and the invariant subspace problem has a positive answer in this case.  So we need to find a different way to extend.

We will make the \goodbf{choice} of using extensions that preserve the Banach algebra structure of the shift.  Namely, we will assume that, in addition to the isometric embeddings \eqref{hiso}, we have extension operations
\begin{equation}\label{bh1}
B(H_1) \stackrel{\phi_1}{\to} B(H_2) \stackrel{\phi_2}{\to} B(H_3) \to \dots
\end{equation}
that are isometric (unital)\footnote{The zero extension $T \mapsto \pi_n^* T \pi_n$ would not be considered a unital Banach algebra morphism here, because it does not map the unit of $B(H_n)$ to the unit of $B(H)$ (or $B(H_{n+1})$).}  Banach algebra morphisms which are compatible with the embeddings \eqref{hiso} in the sense that
\begin{equation}\label{compatibility} \phi_n(S) \iota_n = \iota_n S \end{equation}
for all $S \in B(H_n)$, that is to say $\phi_n(S) \colon H_{n+1} \to H_{n+1}$ extends $S \colon H_n \to H_n$ after identifying $H_n$ with a subspace of $H_{n+1}$.  Any operator $S \in B(H_n)$ then has a sequence of extensions $\phi_n(S) \in B(H_{n+1})$, $\phi_{n+1}(\phi_n(S)) \in B(H_{n+2})$, etc. with the same norm as $S$, which can easily be seen to converge in the weak sense to a limit $\hat S \in B(H)$, with the extension map $S \mapsto \hat S$ being another isometric Banach algebra morphism.  We can then hope that the extensions $\hat T_n \in B(H)$ converge in operator norm (not just the weak sense) to a limiting shift $T \in B(H)$.

One way in which one can obtain such a sequence \eqref{bh1} of extensions is if each $H_{n+1}$ is a tensor product of the previous $H_n$ with another space, and in particular if
$$ H_{n+1} = H_n \otimes \C^{D_n} \equiv H_n^{D_n}$$
for some natural numbers $D_n$.  One can then define extension maps $\phi_n \colon B(H_n) \to B(H_{n+1})$ by ampliation
$$ \phi_n(S) \coloneqq S \otimes 1$$
thus
\begin{equation}\label{phin-ext}
 \phi_n(S) (x_1,\dots,x_{D_n}) = (S x_1, \dots, S x_{D_n})
\end{equation}
or in block matrix form
\begin{equation}\label{phin-block}
     \phi_n(S) = \begin{pmatrix}
     S & 0 & \dots & 0 \\
     0 & S & \dots & 0 \\
     \vdots & \vdots & \ddots & \vdots \\
     0 & 0 & \dots & S
\end{pmatrix}.
\end{equation}
This is clearly an isometric unital Banach algebra morphism, and the limiting extensions $\hat S$ are then basically an iterated ampliation:
$$ \hat S = S \otimes 1 \otimes 1 \otimes \dots.$$
These will be the extension operations that we will actually \goodbf{choose} in our construction.

To find a compatible embedding $\iota_n \colon H_n \to H_{n+1}$, there are multiple choices.  One can for instance \badbf{choose} to embed $H_n$ into the first component of $H_{n+1} = H_n^{D_n}$ by setting
$$ \iota_n(x) \coloneqq (x,0,\dots,0) $$
for $x \in H_n$, or instead \badbf{choose} to embed into the last component by
$$ \iota_n(x) \coloneqq (0,\dots,0,x).$$
But these are not the only choices; given any complex numbers $c_1,\dots,c_{D_n}$ with $|c_1|^2 + \dots + |c_{D_n}|^2 = 1$, the embedding
$$ \iota_n(x) \coloneqq (c_1 x, \dots, c_{D_n} x) $$
is easily seen to be compatible with the ampliation map $\phi_n$, in the sense of \eqref{compatibility}.  The ability to \goodbf{choose} such ``diagonal'' embeddings is a key innovation in \cite{claude2026counterexample}, and will be crucial to establish the desired reach properties.

\begin{remark}\label{limit-lit}  Some features of this framework can be placed in a broader context.  Firstly, as $\iota_n(H_n)$ is invariant under both $\phi_n(S)$ and $\phi_n(S)^* = \phi_n(S^*)$, each $H_n$ is a reducing subspace for the extensions $\hat T_n$.  Thus, if $P_n$ denotes the orthogonal projection onto $H_n$, then $\|[T,P_n]\| \leq 2 \|T - \hat T_n\| \to 0$, so the limiting operator $T$ will be \emph{quasidiagonal}.  This is consistent with (and is a strong form of) the necessary condition, coming from the theory of quasitriangular operators initiated by Halmos \cite{Halmos1968}, that any counterexample to the invariant subspace problem must be \emph{biquasitriangular}: by the work of Apostol, Foias, and Voiculescu \cite{ApostolFoiasVoiculescu1973}, if $T$ or $T^*$ fails to be quasitriangular, then some translate $T - \lambda$ is semi-Fredholm with non-zero index, which forces $T$ or $T^*$ to have an eigenvalue, and hence $T$ to have a non-trivial closed invariant subspace.

Secondly, writing $H_{n+1} = H_n \otimes \C^{D_n}$ and $\iota_n(x) = x \otimes c^{(n)}$ with $c^{(n)} = (c_1,\dots,c_{D_n})$, the space $H$ can be identified with the (incomplete) infinite tensor product $H_1 \otimes \bigotimes_{n=1}^\infty (\C^{D_n}, c^{(n)})$ with respect to the reference unit vectors $c^{(n)}$, and the operators $\hat T_n$, and hence $T$, lie in the norm closure of $\bigcup_n B(H_n) \otimes 1$, which is a UHF $C^*$-algebra acting irreducibly on $H$; this gives one precise sense in which $H$ resembles the state space of an infinite quantum computer.  Badea \cite[\S 3.e]{Badea2026b} observes that the construction can be arranged inside the UHF algebra of type $2^\infty$ in this product-vector representation, and that the choice of representation is essential (in the direct sum of two copies of this representation, every element of the algebra has a non-trivial closed invariant subspace).  Limits of finite matrices inside the closely related hyperfinite II$_1$ factor, in its tracial representation, have previously been studied as candidates for (hyper)invariant subspace questions: for instance, the quasinilpotent operators $\sum_n c_n I^{\otimes(n-1)} \otimes V \otimes I \otimes \dots$ (with $V^2=0$ and $(c_n) \in \ell^1$) of Tucci \cite{Tucci2008}, which are norm limits of iterated ampliations of nilpotent matrices, and the DT-operators of Dykema and Haagerup, which are limits in $*$-distribution of random upper triangular matrices \cite{DykemaHaagerup2004}.  However, these operators were shown to have non-trivial closed invariant (and, in the DT case, hyperinvariant) subspaces, and Haagerup and Schultz \cite{HaagerupSchultz2009} showed that every operator in a II$_1$ factor whose Brown measure is not a point mass has non-trivial closed hyperinvariant subspaces affiliated with the factor.  See also \cite{Badea2026a, Nayak2026a} for further expositions of the construction in \cite{claude2026counterexample}, \cite{Badea2026b} for variants that are quasinilpotent, or that act on real Hilbert spaces, and \cite{Chan2026, Nayak2026b} for analogues inside hyperfinite factors of types II$_\infty$ and III (the latter starting from \cite{OpenAI2026}), in which $T$ generates the factor and has no non-trivial invariant projections in it.
\end{remark}

Because the extension operations $S \mapsto \hat S$ are isometric Banach algebra morphisms, it is not hard to see that
\begin{equation}\label{range-ext}
      \Reach(H_n, T_n, v_n, w_n) = \Reach(H, \hat T_n, v_n, w_n)
\end{equation}
for all $n$ and all $v_n,w_n \in H_n$.  Also, as $(H_n,T_n)$ is finite-dimensional, $T_n$ has a minimal polynomial, and hence $\hat T_n$ does also. From Lemma \ref{lsc} we then have\footnote{Strictly speaking, in Lemma \ref{lsc} the implied constant depends on $\hat T_n$ rather than $T_n$; but an inspection of the proof, and the isometric nature of the extension morphism $T_n \mapsto \hat T_n$, allows one to write the constant in terms of $T_n$ rather than $\hat T_n$.}
$$\Reach(H, T, v_n, w_n) \geq \Reach(H, \hat T_n, v_n, w_n) - O_{T_n}(\|T - \hat T_n \|)$$
if $\|v_n\|, \|w_n\|, \|T\| \leq 2$ (say).  To deal with the error term, we \goodbf{choose} to demand that the $\hat T_n$ converge very rapidly in operator norm.  Specifically, we will ask for the bound
\begin{equation}\label{epsn}
\| \hat T_{n+1} - \hat T_n \| \ll_{\eps_{\leq n}} \eps_{n+1}.
\end{equation}
By telescoping series and passing to the limit, we then have (if the $\eps_n$ are chosen to be sufficiently rapidly decreasing) that the $\hat T_n$ converge in operator norm to $T \in B(H)$ with
$$ \| T - \hat T_n \| \ll_{\eps_{\leq n}} \eps_{n+1},$$
and so
$$\Reach(H, T, v_n, w_n) \geq \Reach(H, \hat T_n, v_n, w_n) - O_{\eps_{\leq n}}(\eps_{n+1}).$$
From \eqref{reach-1}, \eqref{reach-2}, \eqref{range-ext} we then have
$$\Reach(H, T, v, w) \geq \Reach(H_n, T_n, v_n, w_n) - O_{\eps_{\leq n}}(\eps_{n+1}) - O( \|v-v_n\| + \|w-w_n\|)$$
if $v, w \in H$ with $\|v\|, \|w\| \leq 2$.  Taking limit superior as $n \to \infty$, we conclude

\begin{proposition}[Limiting lower bound]\label{llb}  Let $v_n, w_n \in H_n$ converge to $v,w \in H$ respectively, with $\|v\|, \|w\| < 2$.  Suppose we have the bound \eqref{epsn}, with $\|T_n\| < 2$ for all $n$.  Then (if the $\eps_n$ are chosen sufficiently rapidly decreasing), we have
$$ \Reach(H,T, v, w) \geq \limsup_{n \to \infty} \Reach(H_n, T_n, v_n, w_n).$$
\end{proposition}

In particular, to obtain the reach property $\Reach(H,T,v,w) > 0$, it will suffice to obtain an eventually uniform lower bound
\begin{equation}\label{range-eventually}
\Reach(H_n, T_n, v_n, w_n) \geq \mu
\end{equation}
for some $\mu > 0$ and all sufficiently large $n$, where $v_n, w_n \in H_n$ converge to $v,w$ respectively.  A natural \goodbf{choice} for $v_n,w_n$ here will be the orthogonal projections of $v,w$ respectively to $H_n$, and in fact this choice will work for the final argument.

To summarize: our goal is now to find a sequence of blocks $(H_n, T_n, e_n)$ depending on $\eps_{\leq n}$, connected to each other both by a sequence of embeddings \eqref{hiso} and a sequence of extension operations \eqref{bh1}, for which one has the rapid convergence \eqref{epsn}, and for which  one has the eventually uniform lower bound \eqref{range-eventually} for all unit vectors $v,w \in H$ and sufficiently large $n$ (where the lower bound $\mu$ can depend on $v,w$ but is independent of $n$).

This is encouraging progress, because now we are working almost entirely with finite-dimensional shifts $(H_n, T_n)$, rather than with the limiting shift $(H,T)$.  But the hard work remains: how can we obtain a \emph{uniform} lower bound \eqref{range-eventually}?

\section{A fork in the road: what embeddings to use?}

In order to get started with proving the lower bound \eqref{range-eventually}, a reasonable first guess would be to apply the lower bound in Corollary \ref{cor-reach} to the block $(H_n, T_n, e_n)$ and to the projections $v_n, w_n$, for some suitable left/right pair $V_n^- \colon H_n \to H_n^-$, $V_n^+ \colon H_n \to H_n^+$ that have not yet been defined.  We can list the immediate obstacles with this strategy:

\begin{itemize}
\item[(i)] The bound in Corollary \ref{cor-reach} does not seem to give the required uniformity in $n$ that is crucial for the strategy to work.
\item[(ii)] We need to verify that the maps $V_n^-, V_n^+$  are a left/right pair.
\item[(iii)] Corollary \ref{cor-reach} requires the additional hypotheses $\|V_n^- v_n\|, \|V_n^+ w_n\| \geq c$, that do not seem to have a ready justification.
\end{itemize}

Obstruction (i) is quite non-trivial, and will be discussed in later sections.  Obstruction (ii) also will require a small amount of effort to overcome, due to the slightly convoluted nature of the construction of the shift $T_n$ that we will present later. In this section we focus on resolving Obstruction (iii).  The key point is that as the $v_n, w_n$ are converging to $v, w$ respectively, we expect to have $v_n \approx v_{n-1}$ and $w_n \approx w_{n-1}$ for $n$ large enough.  In particular, we expect $v_n, w_n \in H_n$ to lie close to the subspace $H_{n-1}$ of $H_n$.  The idea introduced in \cite{claude2026counterexample} is to embed $H_{n-1}$ into $H_n$ ``diagonally'', in such a manner that the conditions $\|V_n^- v_n\|, \|V_n^+ w_n\| \geq c$ become automatic.

There is some freedom in how to achieve this, but in \cite{claude2026counterexample} the following choices are taken:

\begin{itemize}
\item Each space $H_n$ is \goodbf{chosen} to be a tensorization
$$ H_n = H_{n-1} \otimes \C^{D_n} \equiv H_{n-1}^{D_n}$$
of the previous space $H_{n-1}$, where the dimension $D_n$ is to be chosen suitably in terms of $\eps_1,\dots,\eps_n$, thus $d_n = D_n d_{n-1}$, where $d_n$ denotes the dimension of $H_n$.  A key point here is that we will be able to choose $D_n$ to be quite large depending on these parameters; in particular, we will have $D_n > 1$, so that the dimensions $d_n$ go to infinity.
We use $e_{n,1},\dots,e_{n,D_n}$ to denote\footnote{The author considered \badbf{choosing} bra-ket notation such as $|n, j\rangle$ in place of $e_{n,j}$, but ultimately found that this did not shed any additional insight on the argument.} the standard basis of $\C^{D_n}$, thus a typical element of $H_n$ takes the form
$$ x_1 \otimes e_{n,1} + \dots + x_{D_n} \otimes e_{n,D_n} = (x_1,\dots,x_{D_n})$$
for some $x_1,\dots,x_{D_n} \in H_{n-1}$.
\item The isometric embedding $\iota_{n-1} \colon H_{n-1} \to H_n$ will be \goodbf{chosen} as the diagonal embedding
\begin{equation}\label{iota-embed}
      \iota_{n-1}(x) \coloneqq \frac{1}{\sqrt{2}} x \otimes e_{n,1} + \frac{1}{\sqrt{2}} x \otimes e_{n,D_n}
= (\frac{1}{\sqrt{2}} x, 0, \dots, 0, \frac{1}{\sqrt{2}} x).
\end{equation}
\item The extension morphism $\phi_{n-1} \colon B(H_{n-1}) \to B(H_n)$ will be \goodbf{chosen} to be ampliation
\begin{equation}\label{ampl}
     \phi_{n-1}(X) \coloneqq X \otimes 1,
\end{equation}
as per \eqref{phin-ext} and \eqref{phin-block}.  As discussed previously, this extension $\phi_{n-1}$ is compatible with the ``diagonal'' embedding $\iota_{n-1}$.
\item The operators $V_n^\pm \colon H_n \to H_{n-1}$ will be \goodbf{chosen} by the formulae
\begin{equation}\label{vnp-def}
     V_n^- (x_1,\dots,x_{D_n}) \coloneqq \sqrt{2} x_1; \quad V_n^+ (x_1,\dots,x_{D_n}) \coloneqq \sqrt{2} x_{D_n},
\end{equation}
thus selecting the first and last components of $H_{n-1}^{D_n}$ respectively.  The presence of the normalizing factor $\sqrt{2}$ will be explained shortly.
\item The construction of the shift $T_n$ and the cyclic element $e_n$, as well as the verification of \eqref{epsn}, will be postponed for now.
\end{itemize}

\begin{figure}[ht]
\centering
\begin{tikzcd}[column sep=9em, row sep=9em]
H_{n-1}
  \arrow[r, hook, "\iota_{n-1}" description]
  \arrow[d, "T_{n-1}"']
& H_n
  \arrow[l, bend right=30, "V_n^-"']
  \arrow[l, bend left=30, "V_n^+"]
  \arrow[d, shift right=2ex, "\phi_{n-1}(T_{n-1})"']
  \arrow[d, shift left=2ex, "T_n"]
  \arrow[d, phantom, "\approx"]
&[-4em] \cdots
&[-4em] H
  \arrow[d, shift right=4ex, "\hat T_{n-1}"']
  \arrow[d, "\hat T_n" description]
  \arrow[d, shift left=4ex, "T"]
\\
H_{n-1}
  \arrow[r, hook, "\iota_{n-1}" description]
& H_n
  \arrow[l, bend right=30, "V_n^-"']
  \arrow[l, bend left=30, "V_n^+"]
& \cdots
& H
\end{tikzcd}
\caption{The maps between adjacent spaces $H_{n-1}$, $H_n$, together with the extensions $\hat T_{n-1}, \hat T_n$ of $T_{n-1}, T_n$ to the limiting space $H$, and their limit $T$.  We caution that the diagram is not fully commutative; however there are several partial or approximate commutativity relations within this diagram, such as \eqref{vpn-iota}, \eqref{compatibility}, or \eqref{epsn}, that are established as part of the construction.}\label{fig-maps}
\end{figure}
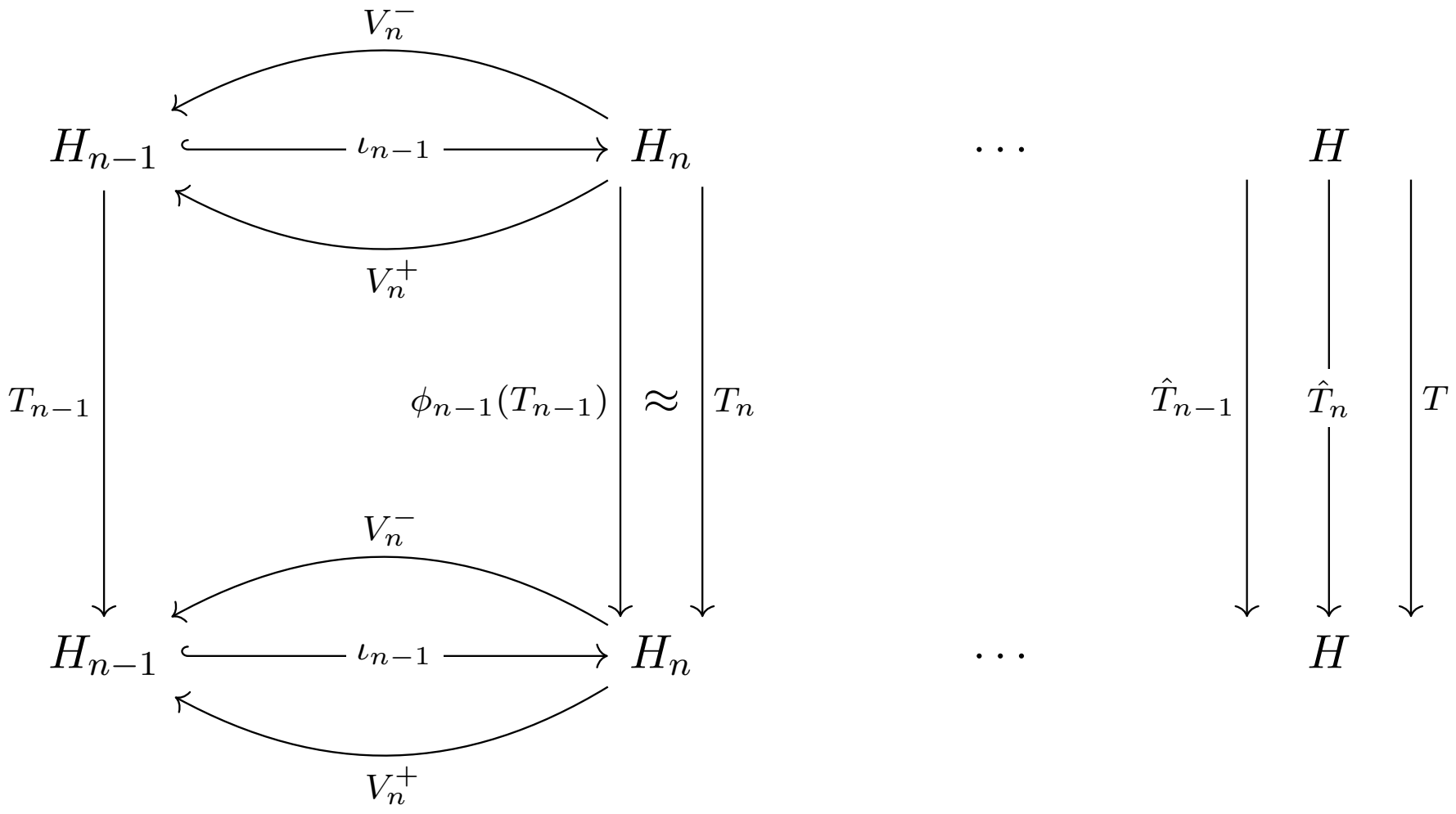

These maps are summarized in Figure \ref{fig-maps}.

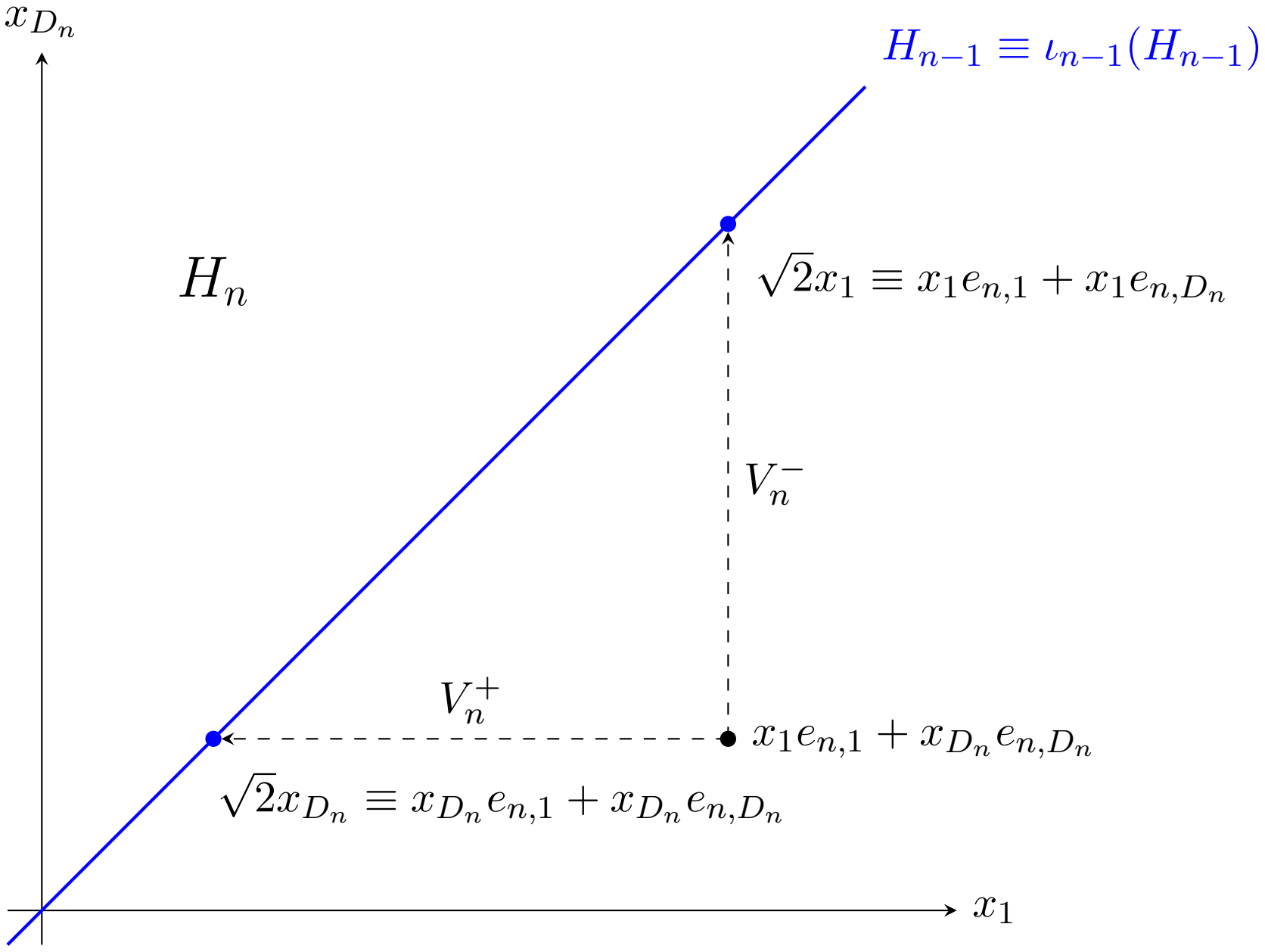
\begin{figure}
\centering
\begin{tikzpicture}[>=stealth]
  \draw[->] (-0.3,0) -- (8,0) node[right] {$x_1$};
  \draw[->] (0,-0.3) -- (0,7.5) node[above] {$x_{D_n}$};
  \node at (1.5,5.5) {\Large $H_n$};
  \draw[thick,blue] (-0.3,-0.3) -- (7.2,7.2)
    node[above right] {$H_{n-1} \equiv \iota_{n-1}(H_{n-1})$};
  \coordinate (P) at (6,1.5);
  \coordinate (Pm) at (6,6);
  \coordinate (Pp) at (1.5,1.5);
  \draw[->,dashed,shorten >=2pt] (P) -- (Pm)
    node[midway,right] {$V_n^-$};
  \draw[->,dashed,shorten >=2pt] (P) -- (Pp)
    node[midway,above] {$V_n^+$};
  \fill (P) circle (2pt) node[right=2pt] {$x_1 e_{n,1} + x_{D_n} e_{n,D_n}$};
  \fill[blue] (Pm) circle (2pt);
  \fill[blue] (Pp) circle (2pt);
  \node[anchor=north west] at (6.1,5.9)
    {$\sqrt{2} x_1 \equiv x_1 e_{n,1} + x_1 e_{n,D_n}$};
  \node[anchor=north west] at (1.4,1.35)
    {$\sqrt{2} x_{D_n} \equiv x_{D_n} e_{n,1} + x_{D_n} e_{n,D_n}$};
\end{tikzpicture}
\caption{The non-orthogonal projections $V_n^\pm \colon H_n \to H_{n-1}$, depicted in the plane spanned by the coordinates $x_1, x_{D_n}$ (suppressing the intermediate coordinates $x_2,\dots,x_{D_n-1}$).  The diagonal $x_1 = x_{D_n}$ is the embedded copy $\iota_{n-1}(H_{n-1})$ of $H_{n-1}$.  The projection $V_n^-$ moves a point vertically onto this diagonal, and $V_n^+$ moves it horizontally.}\label{fig-proj}
\end{figure}

With the normalizing factor of $\sqrt{2}$, the $V_n^\pm$ are both left inverses of $\iota_{n-1}$:
\begin{equation}\label{vpn-iota}
 V_n^\pm \iota_{n-1} x = x \textrm{ for all } x \in H_{n-1}.
\end{equation}
If we view $H_{n-1}$ as a (diagonally) embedded subspace of $H_n$, then the $V_n^\pm$ become non-orthogonal projections from $H_n$ to $H_{n-1}$; see Figure \ref{fig-proj}.  Observe that the $V_n^\pm$ are not contractions; their operator norm is $\sqrt{2}$.  This factor of $\sqrt{2}$ is not too dangerous so long as one is only moving between two adjacent spaces $H_{n-1}, H_n$; however it will cause some difficulties later in the argument when we need to iterate and try to relate two distant spaces $H_n, H_N$ to each other.

From \eqref{vpn-iota} we have
$$ V_n^- v_{n-1} = v_{n-1}$$
and hence by the triangle inequality
$$ \|V_n^- v_n\| \geq \|v_{n-1}\| - \sqrt{2} \|v_n - v_{n-1} \|.$$
Since the $v_n$ are converging to the unit vector $v$, the right-hand side converges to $1$. We thus have
$$ \|V_n^- v_n\| \geq \frac{1}{2}$$
(say) for $n$ large enough, and similarly
$$ \|V_n^+ w_n\| \geq \frac{1}{2}.$$
Thus, assuming that we can select $T_n$ and $e_n$ so that $V_n^-, V_n^+$ annihilate $\mathrm{span}(T_n^j e_n, \dots, T_n^{d_n-1} e_n)$ and $\mathrm{span}(T^j_n e_n, \dots, T^{d_n-1}_n e_n)^\perp$ respectively for a suitable $j$, we can use Corollary \ref{cor-reach} to obtain the bound
\begin{equation}\label{hnt}
 \Reach(H_n, T_n, v_n, w_n) \gg_{\eps_{\leq n}} 1
\end{equation}
for sufficiently large $n$.  This is certainly moving in the direction of \eqref{range-eventually}, but we still have not overcome Obstruction (i): the lower bound obtained here is not uniform in $n$.  We turn to discussing this issue next.

\begin{remark}\label{embed-lit}  Inductive constructions in which an operator is assembled scale by scale from finite pieces, with earlier configurations repeated at several locations and separated from each other so that their interactions can be controlled, are a common feature of the Enflo and Read counterexamples on Banach spaces \cite{Enflo1987, Beauzamy1985, Read1984, GrivauxRoginskaya2014}.  For instance, in the Read-type constructions, as systematized in \cite{GrivauxRoginskaya2014}, a single forward shift $Te_j = e_{j+1}$ is defined on a carefully chosen sequence of vectors $e_j$, built using ``working intervals'' in which earlier configurations are repeated, separated by very long ``lay-off intervals'' on which $T$ acts as a forward weighted shift with weights extremely close to $1$, in order to prevent side effects from one working interval on another.  However, in those constructions the finite-dimensional spaces $\mathrm{span}(e_0,\dots,e_j)$ are nested by inclusion of initial coordinates, rather than by the endpoint-diagonal embedding \eqref{iota-embed}; and the limiting operator is not presented as a limit of perturbed ampliations $T_n \otimes 1$.  The author is not aware of a direct precedent in the literature for the use of the embedding \eqref{iota-embed}, with its two left inverses $V_n^\pm$.  Ampliation itself is of course a standard operation in operator theory.
\end{remark}

\section{A fork in the road: how to connect small shifts with large shifts?}\label{ninth-sec}

As we have just seen, the bound \eqref{hnt}, valid for a sufficiently large scale $n$, is not sufficiently uniform to achieve our goal \eqref{range-eventually}.  But suppose one could obtain the more general bound
\begin{equation}\label{hnt-better}
 \Reach(H_N, T_N, v_N, w_N) \gg_{\eps_{\leq n}} 1
\end{equation}
for all sufficiently large $n$ and all $N \geq n$; note carefully that the shift here comes from the large scale $N$, but the epsilon parameters are associated to the smaller scale $n$.  Then we could recover \eqref{range-eventually} by sending $N$ to infinity while holding $n$ fixed (but large).  So our \goodbf{choice} of strategy will be to somehow adapt the proof of \eqref{hnt} to a two-scale setting involving a small block $(H_n,T_n,e_n)$ and a large block $(H_N, T_N, e_N)$, with the key difficulty being to make the main terms in the bounds depend only on the small block and not on the large block.

In order to do this, we need the small shift $(H_n, T_n)$ and large shift $(H_N, T_N)$ to ``talk'' to each other.  Let us proceed abstractly at first, in which one has two finite-dimensional shifts $(H,T), (H',T')$, and one wants to somehow use control on reach on the former shift to imply control on reach for the latter shift.  One natural \badbf{choice} to connect the two shifts is to introduce some bounded linear operator $S \colon H' \to H$ between the two spaces.

Now suppose that we wish to lower bound $\Reach(H',T',v,w)$ for some $v, w \in H'$.  We apply $S$ to $v,w$ to obtain vectors $Sv$, $Sw$ in $H$.  From \eqref{qreach-def} (and the compactness provided by the hypothesis of finite dimensionality) we can find $p \in \C[z]$ with $\|p(T)\| \leq 1$ such that
$$ |\langle p(T) Sv, Sw \rangle| = \Reach(H,T,Sv,Sw).$$
We can rearrange the left-hand side as
$$ |\langle S^* p(T) S v, w \rangle|.$$
To get reach bounds for $T'$ out of this, it is natural to try to approximate $S^* p(T) S$ by some polynomial of $T'$.  At this current level of abstraction, we shall simply do this by fiat, making the assumption that for every polynomial $p$ there exists a polynomial $p'$ with the operator norm bound
\begin{equation}\label{pps}
 \| p'(T') - S^* p(T) S \| \leq \delta \|p(T) \|
\end{equation}
for some $\delta > 0$.  In particular, by the triangle inequality, for our particular choice of $p$ we would have
$$ \|p'(T')\| \leq \|S\|^2 + \delta$$
and by Cauchy--Schwarz we have
$$ |\langle p'(T')v, w \rangle| \geq \Reach(H,T,Sv,Sw) - \delta \|v\| \|w\|.$$
By \eqref{qreach-def}, we thus obtain the bound
\begin{equation}\label{sdel}
 (\|S\|^2 + \delta) \Reach(H',T',v,w) \geq \Reach(H,T,Sv,Sw) - \delta \|v\| \|w\|.
\end{equation}
The lesson here is that we can transfer lower bounds on reach from $(H_n,T_n)$ to $(H_N,T_N)$ as long as we can provide an operator $S \colon H_N \to H_n$ which has the approximation property \eqref{pps}.

As it turns out, however, this simple approach will be too restrictive: the loss of $\|S\|^2$ in the estimates means that we need to keep the operator norm of $S$ connecting the two spaces $H_N, H_n$ to be uniformly bounded, which limits the choices of $S$ available (mostly to orthogonal projections) once $N$ becomes much larger than $n$.  This in turn makes it difficult to achieve the approximation property \eqref{pps}.

To add more flexibility, in \cite{claude2026counterexample} the \goodbf{choice} was taken to exploit the probabilistic method and work with a \emph{random} choice of $S$.  At this level of abstraction, we will not need to specify exactly how this random operator is generated, but to avoid issues of integrability let us assume that $S$ is drawn from some finite set $S_1,\dots,S_M \colon H' \to H$ of candidate maps, with some probability distribution (ultimately we will choose a uniform distribution, though this will not matter for the current abstract discussion).  By the preceding discussion, for each outcome of $S$ we can find a polynomial $p_S$ with $\|p_S(T)\| \leq 1$ such that
$$ |\langle S^* p_S(T) Sv, w \rangle| = \Reach(H,T,Sv,Sw).$$
By rotating each $p_S$ by an appropriate phase we can in fact assume that
$$ \langle S^* p_S(T) Sv, w \rangle = \Reach(H,T,Sv,Sw)$$
and then on taking expectations we conclude
$$ \langle \E S^* p_S(T) Sv, w \rangle = \E \Reach(H,T,Sv,Sw).$$
Now we assume the following approximation property: for any polynomials $p_{S_1},\dots,p_{S_M}$ there exists a polynomial $p'$ with
\begin{equation}\label{pps-t}
 \| p'(T') - \E S^* p_S(T) S \| \leq \delta \sup_{1 \leq m \leq M} \|p_{S_m}(T) \|
\end{equation}
for some $\delta>0$.  We also assume a bound of the form
\begin{equation}\label{ess}
 \| \E S^* p_S(T) S \| \leq A \sup_{1 \leq m \leq M} \|p_{S_m}(T) \|
\end{equation}
for any polynomials $p_{S_1},\dots,p_{S_M}$.  Then by the previous arguments we obtain the inequality
\begin{equation}\label{sdel-better}
     (A + \delta) \Reach(H',T',v,w) \geq \E \Reach(H,T,Sv,Sw) - \delta \|v\| \|w\|
\end{equation}
that generalizes \eqref{sdel}.

We formalize the above discussion with a definition:

\begin{definition}[Random maps]  Let $A,\delta > 0$.  An \emph{$(A,\delta)$-random map} from $(H',T')$ to $(H,T)$ is a random bounded linear operator $S \colon H' \to H$ taking values amongst a finite number of candidates $S_1,\dots,S_M$, such that for any $p_{S_1},\dots,p_{S_M} \in \C[z]$, the bound \eqref{ess} holds, and also there exists $p' \in \C[z]$ obeying \eqref{pps-t}.
\end{definition}

Thus, we have just established the inequality \eqref{sdel-better} for any $v,w \in H'$ and any $(A,\delta)$-random map $S$ from $(H',T')$ to $(H,T)$.

The condition \eqref{ess} can be simplified significantly.  Setting $p = 1$, we conclude that
 $$ \| \E S^* S \| \leq A$$
 and hence by Cauchy--Schwarz we have the averaged operator bound
 \begin{equation}\label{sv}
\E \|S v\|^2 = \langle \E S^* S v, v \rangle \leq A \|v\|^2
 \end{equation}
 for any $v \in H'$.  Conversely, if \eqref{sv} holds, then for any bounded operators $B_{S_1},\dots,B_{S_M} \in B(H)$ (not necessarily polynomials in $T$) and unit vectors $v,w \in H'$, we have from Cauchy--Schwarz (both in $H$ and in the probability space) that
\begin{align*}
|\langle \E S^* B_S S v, w \rangle| &= |\E \langle B_S S v, S w \rangle | \\
&\leq \sup_{1 \leq m \leq M} \|B_{S_m}\| \, \E (\| Sv \| \| Sw \|) \\
&\leq \sup_{1 \leq m \leq M} \|B_{S_m}\| (\E \| Sv \|^2)^{1/2} (\E \| Sw \|^2)^{1/2} \\
&\leq A \sup_{1 \leq m \leq M} \|B_{S_m}\|,
\end{align*}
and on taking suprema in $v,w$ we obtain
\begin{equation}\label{ess-op}
\| \E S^* B_S S \| \leq A \sup_{1 \leq m \leq M} \|B_{S_m}\|.
\end{equation}
Specializing to $B_{S_m} = p_{S_m}(T)$ recovers \eqref{ess}.  Thus \eqref{ess}, \eqref{sv}, and \eqref{ess-op} are all equivalent\footnote{This equivalence can be viewed as an instance of the ``$TT^*$ method'' from harmonic analysis; see, e.g., \cite{Stein1993}.}, which informally asserts that the random maps $S$ are bounded ``on average'' in some sense.

A convenient thing about the random map property is that it composes well:

\begin{lemma}[Composition of random maps]\label{compose}  Let $(H,T)$, $(H',T')$, and $(H'',T'')$ be shifts, and let $S \colon H' \to H$ and $S' \colon H'' \to H'$ be $(A,\delta)$-random and $(A',\delta')$-random maps respectively between the indicated shifts.  We take the random variables $S,S'$ to be independent.  Then the composition $SS' \colon H'' \to H$ is an $(AA', A \delta' + A' \delta + \delta \delta')$-random map.
\end{lemma}

\begin{proof}  Let $S$ take values in $S_1,\dots,S_M$, and $S'$ take values in $S'_1,\dots,S'_{M'}$.  Suppose one has polynomials $p_{S_m S'_{m'}} \in \C[z]$ for $m=1,\dots,M$, $m' = 1,\dots,M'$, where we normalize $\sup_{m,m'} \|p_{S_m S'_{m'}}(T)\| = 1$ for simplicity.  To establish \eqref{ess} for $SS'$, it suffices by the preceding discussion to verify \eqref{sv}.  But for any $v \in H''$, we can use independence to take expectations in $S$ first (holding $S'$ fixed), and apply \eqref{sv} for $S$ and then for $S'$, to obtain
$$ \E \|SS'v\|^2 = \E_{S'} \E_S \|S(S'v)\|^2 \leq A \E_{S'} \|S'v\|^2 \leq AA' \|v\|^2,$$
as required.  Next, for each $m'=1,\dots,M'$ we can use \eqref{pps-t} to find $p'_{m'} \in \C[z]$ such that
\begin{equation}\label{pmtp}
 \| p'_{m'}(T') - \E S^* p_{S S'_{m'}}(T) S \| \leq \delta
\end{equation}
and hence by \eqref{ess} and the triangle inequality
$$ \| p'_{m'}(T')\| \leq A + \delta.$$
Applying \eqref{pps-t} again, we can find $p'' \in \C[z]$ such that
$$ \| p''(T'') - \E (S')^* p'_{S'}(T') S' \| \leq \delta' (A + \delta),$$
where $p'_{S'} \coloneqq p'_{m'}$ when $S' = S'_{m'}$.  Meanwhile, by independence we have
$$ \E (SS')^* p_{SS'}(T) SS' = \E_{S'} (S')^* \left( \E_S S^* p_{SS'}(T) S \right) S',$$
so that
$$ \E (S')^* p'_{S'}(T') S' - \E (S S')^* p_{S S'}(T) (S S') = \E_{S'} (S')^* B_{S'} S'$$
where for each $m'=1,\dots,M'$ we define the operator
$$ B_{S'_{m'}} \coloneqq p'_{m'}(T') - \E_S S^* p_{S S'_{m'}}(T) S.$$
By \eqref{pmtp}, we have $\|B_{S'_{m'}}\| \leq \delta$ for all $m'$; the $B_{S'_{m'}}$ need not be polynomials in $T'$, but \eqref{ess-op} (applied to $S'$) still applies to give
$$ \| \E (S')^* p'_{S'}(T') S' - \E (S S')^* p_{S S'}(T) (S S') \| \leq A' \delta, $$
giving the desired bound \eqref{pps-t} for $SS'$ from the triangle inequality.
\end{proof}

This lemma makes it favorable to construct random maps from $H_N$ to $H_n$ by iteratively composing random maps from $H_{n+1}$ to $H_n$ for various $n$, although to keep the iteration under control it will be important to have the $A$ parameter be equal to $1$ (as opposed to, say, $2$).

In order to be able to usefully apply Corollary \ref{cor-reach} we will need to establish the hypotheses $\| V_n^- Sv \|, \|V_n^+ Sw \| \geq c$ with high probability.  We will discuss this point later, but note for now that it suggests that the upper bound in \eqref{sv} will need to be close to sharp when applied to $v,w$; we cannot afford to have $Sv$, $Sw$ be too small.

\section{A fork in the road: choose the random maps between adjacent blocks}

Putting all of the above discussion together, we now have an emerging strategy: construct the final counterexample $(H,T)$ to the invariant subspace problem as the limit of a sequence of blocks $(H_n,T_n,e_n)$ constructed using auxiliary small parameters $\eps_1,\dots,\eps_n$, nested using the embedding \eqref{iota-embed} (and the extension operation \eqref{ampl}), with the following conditions relating each block $(H_n,T_n,e_n)$ to the next larger block $(H_{n+1}, T_{n+1}, e_{n+1})$:
\begin{itemize}
\item[(a)] Each $T_{n+1}$ needs to be close to the ampliation $\phi_n(T_n) = T_n \otimes 1$ of $T_n$, in the sense of \eqref{epsn}.
\item[(b)] The projection operators $V_{n+1}^\pm \colon H_{n+1} \to H_n$ need to be a left/right pair for the block $(H_{n+1}, T_{n+1}, e_{n+1})$.
\item[(c)] There needs to be some $(1,\delta)$-random map $S$ from $(H_{n+1},T_{n+1})$ to $(H_n,T_n)$ for some suitably small $\delta$ (e.g., $\delta = O_{\eps_{\leq n}}(\eps_{n+1})$), which is often close to an isometry (otherwise $Sv, Sw$ may become too small after iterating).
\end{itemize}

Roughly speaking, property (b) is needed to get an initial ($n$-dependent) bound on $\Reach(H_n, T_n, v_n, w_n)$ for one large $n$; property (c) (after iteration using Lemma \ref{compose}) is needed to convert this to a more uniform ($N$-independent) bound on $\Reach(H_N, T_N, v_N, w_N)$ for $N \geq n$; and property (a) is then needed to pass to the limit and obtain the final bound on $\Reach(H,T,v,w)$.

In this section we focus on the selection of the random map $S \colon H_{n+1} \to H_n$ needed for step (c).  Recall that we have chosen $H_{n+1}$ to be a power $H_{n+1} = H_n^{D_{n+1}}$ of $H_n$, and we are embedding $H_n$ diagonally into $H_{n+1}$ via the identification
$$ \iota_n \colon x \mapsto (\frac{x}{\sqrt{2}}, 0, \dots, 0, \frac{x}{\sqrt{2}}).$$
A natural \badbf{choice} for the random map $S$ would then simply be the deterministic orthogonal projection onto this diagonally embedded copy $\iota_n(H_n)$ of $H_n$:
$$ S \colon (x_1,\dots,x_{D_{n+1}}) \mapsto \frac{1}{\sqrt{2}} x_1 + \frac{1}{\sqrt{2}} x_{D_{n+1}}.$$
In other words, this choice of $S$ is the adjoint of $\iota_n$.

Being a non-trivial orthogonal projection, this choice of $S$ has an operator norm of one, so we obtain the property \eqref{sv} (or equivalently, \eqref{ess}) with the desired constant $A=1$.  This looks promising!  But it turns out that the property \eqref{pps-t} is difficult to establish with this choice of $S$.  We are asking, for any given polynomial $p$ with $\|p(T_n)\| \leq 1$, to find another polynomial $\tilde p$ such that
$\tilde p(T_{n+1})$ is close to $S^* p(T_n) S$.  We can write this in block matrix form as
$$ \tilde p(T_{n+1}) \approx  \frac{1}{2} \begin{pmatrix}
     p(T_n) & 0 & \dots & 0 & p(T_n) \\
     0 & 0 & \dots & 0 & 0 \\
     \vdots & \vdots & \ddots & \vdots \\
     0 & 0 & \dots & 0 & 0 \\
     p(T_n) & 0 & \dots & 0 & p(T_n)
     \end{pmatrix}
$$
It turns out that the off-diagonal components of this block matrix are difficult to approximate well while simultaneously keeping $T_{n+1}$ nilpotent and close to $T_n \otimes 1$, which are also properties that we need for the argument.  So we will look for other choices of $S$ that are more ``block diagonal''.

Another pair of \badbf{choices} for $S$ is either the maps
$$ V_{n+1}^- \colon (x_1,\dots,x_{D_{n+1}}) \mapsto \sqrt{2} x_1$$
or
$$ V_{n+1}^+ \colon (x_1,\dots,x_{D_{n+1}}) \mapsto \sqrt{2} x_{D_{n+1}}$$
that we have already been using.  The operator $S^* p(T_n) S$ would then take the form
$$   \begin{pmatrix}
     2p(T_n) & 0 & \dots & 0 & 0 \\
     0 & 0 & \dots & 0 & 0 \\
     \vdots & \vdots & \ddots & \vdots \\
     0 & 0 & \dots & 0 & 0 \\
     0 & 0 & \dots & 0 & 0
     \end{pmatrix}
$$
in the former case and
$$   \begin{pmatrix}
     0 & 0 & \dots & 0 & 0 \\
     0 & 0 & \dots & 0 & 0 \\
     \vdots & \vdots & \ddots & \vdots \\
     0 & 0 & \dots & 0 & 0 \\
     0 & 0 & \dots & 0 & 2p(T_n)
     \end{pmatrix}
$$
in the latter case.  These block matrices are now block-diagonal, removing the issue with the previous choice of $S$.  However, a new problem arises: the $V_{n+1}^-, V_{n+1}^+$, being non-orthogonal projections, have an operator norm of $\sqrt{2}$, which is too large: since $\|S^* S\| = 2$, the constant $A$ will need to be taken to be $2$ instead of $1$.  This will cause significant problems when trying to iterate these maps to relate $(H_n,T_n)$ to $(H_N,T_N)$ for large $N$.  One could \badbf{choose} to fix this by dividing out by $\sqrt{2}$, setting $S$ to equal $\frac{1}{\sqrt{2}} V_{n+1}^-$ or $\frac{1}{\sqrt{2}} V_{n+1}^+$.  This allows $A$ to be $1$ again, but there will eventually be a different problem when we iterate to connect $(H_N,T_N)$ to $(H_n,T_n)$; the values of $Sv$ or $Sw$ for $v,w \in H_N$ will typically become exponentially small in $N$, which prevents one from establishing the required lower bounds $\|V_n^- S v \|, \|V_n^+ Sw \| \geq c$.  So one cannot solve this problem by normalizing either of $V_{n+1}^-$ or $V_{n+1}^+$ separately.

A key idea in \cite{claude2026counterexample} is to \goodbf{choose} $S = V_{n+1}^\pm$ \emph{randomly}, equal to $V_{n+1}^-$ with probability $1/2$, and $V_{n+1}^+$ with probability $1/2$.  Now we have
$$ \E \| S(x_1,\dots,x_{D_{n+1}})\|^2 = \frac{1}{2} \|\sqrt{2} x_1\|^2
+ \frac{1}{2} \|\sqrt{2} x_{D_{n+1}}\|^2 = \| (x_1, 0, \dots, 0, x_{D_{n+1}}) \|^2$$
and so we see that \eqref{sv} (or \eqref{ess}) now holds with the ``good'' choice of parameter $A = 1$, rather than $A = 2$.  The expression $\E S^* p_S(T_n) S$ now takes the form
$$
\E S^* p_S(T_n) S = \begin{pmatrix}   p_{V_{n+1}^-}(T_n) & 0 & \dots & 0 & 0 \\
     0 & 0 & \dots & 0 & 0 \\
     \vdots & \vdots & \ddots & \vdots \\
     0 & 0 & \dots & 0 & 0 \\
     0 & 0 & \dots & 0 & p_{V_{n+1}^+}(T_n)
     \end{pmatrix}
$$
so it remains of block-diagonal form.  Finally, because both $V_{n+1}^-$, $V_{n+1}^+$ are left inverses of $\iota_n$, $S$ is a random projection in the sense that
$$ S x = x \textrm{ for all } x \in H_n$$
(where we identify $x$ with $\iota_n(x)$).  This is promising for the purposes of maintaining lower bounds on $\| V_n^- S v\|$ and $\|V_n^+ S w\|$ when we iterate.

The remaining task for (c) is then to ensure that our construction of $T_{n+1}$ permits an approximation of the form
\begin{equation}\label{esps}
\tilde p(T_{n+1}) \approx \begin{pmatrix}   p_{V_{n+1}^-}(T_n) & 0 & \dots & 0 & 0 \\
     0 & 0 & \dots & 0 & 0 \\
     \vdots & \vdots & \ddots & \vdots \\
     0 & 0 & \dots & 0 & 0 \\
     0 & 0 & \dots & 0 & p_{V_{n+1}^+}(T_n)
     \end{pmatrix}
\end{equation}
for polynomials $p_{V_{n+1}^\pm}$ with $\|p_{V_{n+1}^\pm}(T_n)\| \leq 1$, while also maintaining the other properties we need, namely that $T_{n+1}$ is close to $T_n \otimes 1$, and generates a block for which the $V_{n+1}^\pm$ are a left/right pair.  This is the core construction, to which we now turn.

\section{A toy extension problem}\label{eleventh}

We \badbf{choose} a toy extension problem from the above discussion, suppressing the $n$ indices for simplicity:

\begin{problem}[Toy extension problem]\label{toy}  Let $(H,T,e)$ be a block, and $\eps>0$ be a parameter.  Find a block $(H^D, S, e')$ for some $D \geq 2$ obeying the following properties:
\begin{itemize}
     \item (Approximation) $S$ is close to $T \otimes 1$ in the sense that
     \begin{equation}\label{st1}
     \|S - T \otimes 1\| \ll_{H,T,e} \eps.
     \end{equation}
     \item (Left/right pair) The projection operators
\begin{equation}\label{vvdef}
      V^- (x_1 \otimes e_1 + \dots + x_D \otimes e_D) = \sqrt{2} x_1; \quad
V^+ (x_1 \otimes e_1 + \dots + x_D \otimes e_D) = \sqrt{2} x_D \end{equation}
form a left/right pair for $(H^D, S, e')$.
     \item (Split) For any $p_-, p_+ \in \C[z]$ with $\|p_\pm(T)\| \leq 1$, there exists a polynomial $\tilde p$ such that
\begin{equation}\label{approx}
     \left\| \tilde p(S) - \begin{pmatrix}   p_-(T) & 0 & \dots & 0 & 0 \\
     0 & 0 & \dots & 0 & 0 \\
     \vdots & \vdots & \ddots & \vdots \\
     0 & 0 & \dots & 0 & 0 \\
     0 & 0 & \dots & 0 & p_+(T)
     \end{pmatrix} \right\| \ll_{H,T,e} \eps.
\end{equation}
\end{itemize}
\end{problem}

We hope the reader finds it plausible in view of previous discussion that a solution to this problem could potentially be iterated to complete the proof of Theorem \ref{reach-quant-thm}, and thus Theorem \ref{main-thm}.  As it turns out, we won't quite be able to solve this problem; but the failure will suggest a plausible repair to the problem, which will then successfully complete the proof of the main theorem.

In view of the desired approximation property \eqref{st1}, an initial starting \badbf{choice} for $S$ would simply be the ampliation $X \coloneqq T \otimes 1$, or in block matrix form
$$ X = \begin{pmatrix}
T & 0 & \dots & 0 \\
0 & T & \dots & 0 \\
\vdots & \vdots & \ddots & \vdots \\
0 & 0 & \dots & T
\end{pmatrix}.$$
However, $X$ does not generate a block of the required dimension $Dd$, because $X^d = T^d \otimes 1$ vanishes, where $d$ is the dimension of $H$.  To put it another way, using the basis $T^j e \otimes e_i$ of $H^D$ for $j=0,\dots,d-1$ and $i=1,\dots,D$, the operator $X$ does not create a single chain \eqref{shift-block}, but instead creates $D$ disjoint chains
\begin{align*}
e \otimes e_1 \mapsto T e \otimes e_1 \mapsto \dots \mapsto T^{d-1} e \otimes e_1 \mapsto 0, \\
e \otimes e_2 \mapsto T e \otimes e_2 \mapsto \dots \mapsto T^{d-1} e \otimes e_2 \mapsto 0, \\
\vdots \\
e \otimes e_D \mapsto T e \otimes e_D \mapsto \dots \mapsto T^{d-1} e \otimes e_D \mapsto 0.
\end{align*}

So, in the spirit of Remark \ref{reach-perturb}, we need to connect these disjoint chains into a single chain by perturbing $X$ by a very small amount (of magnitude $O(\eps)$ in operator norm) to form a new operator $S$ for which $S^d$ does not vanish.  We \goodbf{choose} to adopt the ansatz
$$ S^d = \eps' Y$$
where $Y \in B(H^D)$ is an operator which we will select to obtain the desired properties, and $\eps'>0$ will be a small parameter (it will be convenient to make it even smaller than $\eps$; fortunately for our argument no lower bound on $\eps'$ beyond positivity will be required).  The operator $Y$ cannot be completely arbitrary: since $S^d$ commutes with $S$, and $S$ is close to $X$, it is reasonable to require that $Y$ commute with $X$.  Also, since $S^{dD}$ has to vanish, we need the nilpotency requirement $Y^D = 0$.  We thus assume the constraints
\begin{equation}\label{ycon}
     XY = YX; \quad Y^D = 0.
\end{equation}
The chain now takes the form
$$
\begin{array}{ccccccccccl}
e' & \mapsto & S e' & \mapsto & S^2 e' & \mapsto & \cdots & \mapsto & S^{d-1} e' & \mapsto & \\
\eps' Y e' & \mapsto & \eps' S Y e' & \mapsto & \eps' S^2 Y e' & \mapsto & \cdots & \mapsto & \eps' S^{d-1} Y e' & \mapsto & \\
\vdots & & \vdots & & \vdots & & & & \vdots & & \\
(\eps')^{D-1} Y^{D-1} e' & \mapsto & (\eps')^{D-1} S Y^{D-1} e' & \mapsto & (\eps')^{D-1} S^2 Y^{D-1} e' & \mapsto & \cdots & \mapsto & (\eps')^{D-1} S^{d-1} Y^{D-1} e' & \mapsto & 0.
\end{array}
$$
Since $S$ is supposed to be close to $X$, we will \goodbf{choose} to adopt the ansatz that $S$ is identical to $X$ on each of the rows here (excluding the final arrow of each row), so that $(H^D, S, e')$ gives the chain
\begin{equation}\label{chain}
\begin{array}{ccccccccccl}
e' & \mapsto & X e' & \mapsto & X^2 e' & \mapsto & \cdots & \mapsto & X^{d-1} e' & \mapsto & \\
\eps' Y e' & \mapsto & \eps' X Y e' & \mapsto & \eps' X^2 Y e' & \mapsto & \cdots & \mapsto & \eps' X^{d-1} Y e' & \mapsto & \\
\vdots & & \vdots & & \vdots & & & & \vdots & & \\
(\eps')^{D-1} Y^{D-1} e' & \mapsto & (\eps')^{D-1} X Y^{D-1} e' & \mapsto & (\eps')^{D-1} X^2 Y^{D-1} e' & \mapsto & \cdots & \mapsto & (\eps')^{D-1} X^{d-1} Y^{D-1} e' & \mapsto & 0.
\end{array}
\end{equation}
To put it another way, we are taking $S$ to be of the form $S = X + \eps' R$, where $R$ is an operator that maps $X^{d-1} Y^j e'$ to $Y^{j+1} e'$ for $j=0,\dots,D-1$, and maps $X^i Y^j e'$ to $0$ for $i=0,\dots,d-2$ and $j=0,\dots,D-1$.  In order for this to be well defined, we need
\begin{equation}\label{basis}
     (X^i Y^j e')_{0 \leq i < d; 0 \leq j < D} \text{ are linearly independent.}
\end{equation}
In particular, we obtain \eqref{st1} if $\eps'$ is sufficiently small depending on $e', X, Y, \eps$.

The actions of $X$ and $Y$ are readily apparent using \eqref{chain} as a basis: the operator $X$ shifts a basis element to the right (annihilating anything on the rightmost column), while the operator $Y$ shifts a basis element downwards and multiplies by $1/\eps'$ (annihilating the final row).

We need $V^-, V^+$ to be a left/right pair for this shift.  The kernels of $V^-$, $V^+$ are the orthogonal complements of $H \otimes e_1$ and $H \otimes e_D$ respectively.  Inspecting \eqref{perpy}, we require the span of some final segment of \eqref{chain} to contain $H \otimes e_D$ and be orthogonal to $H \otimes e_1$.

We can \goodbf{choose} to use the bottom $k$ rows of \eqref{chain} for some $1 \leq k \leq D$ to form this final segment.  One reason for doing so is that the span of those rows can be viewed as the kernel of $Y^k$, or equivalently as the range of $Y^{D-k}$.  So, to obtain the left/right property it will suffice to find $1 \leq k \leq D$ with the following two properties:
\begin{itemize}
\item The range of $Y^{D-k}$ is orthogonal to $H \otimes e_1$.
\item $H \otimes e_D$ is annihilated by $Y^k$.
\end{itemize}

The main outstanding task is then to accomplish the approximation \eqref{approx}.  Since the extension map $\phi \colon T \mapsto T \otimes 1$ is an algebra morphism, we already have
$$ p_\pm(X) =
\begin{pmatrix}
p_\pm(T) & 0 & \dots & 0 \\
0 & p_\pm(T) & \dots & 0 \\
\vdots & & \ddots & \vdots \\
0 & 0 & \dots & p_\pm(T)
\end{pmatrix}
$$
and so as $S$ is close to $X$, we would expect (as per \eqref{ptt}) to have
$$ p_\pm(S) \approx
\begin{pmatrix}
p_\pm(T) & 0 & \dots & 0 \\
0 & p_\pm(T) & \dots & 0 \\
\vdots & & \ddots & \vdots \\
0 & 0 & \dots & p_\pm(T)
\end{pmatrix}
$$
So to obtain an approximation \eqref{approx}, it would suffice to obtain approximations of the form
\begin{equation}\label{qminus} q_-(X,Y) \approx
\begin{pmatrix}
1 & 0 & \dots & 0 \\
0 & 0 & \dots & 0 \\
\vdots & & \ddots & \vdots \\
0 & 0 & \dots & 0
\end{pmatrix}
\end{equation}
and
\begin{equation}\label{qplus} q_+(X,Y) \approx
\begin{pmatrix}
0 & 0 & \dots & 0 \\
0 & 0 & \dots & 0 \\
\vdots & & \ddots & \vdots \\
0 & 0 & \dots & 1
\end{pmatrix}
\end{equation}
for some polynomials $q_\pm$ of two (commuting) variables, since one would then expect to have
$$ p_-(S) q_-(S, \frac{1}{\eps'} S^d) + p_+(S) q_+(S, \frac{1}{\eps'} S^d) \approx
\begin{pmatrix}
p_-(T) & 0 & \dots & 0 \\
0 & 0 & \dots & 0 \\
\vdots & & \ddots & \vdots \\
0 & 0 & \dots & p_+(T)
\end{pmatrix}.
$$
The presence of the large factor $\frac{1}{\eps'}$ in the above representation may seem concerning, but it will end up being harmless, as we do not need to bound the coefficients of the polynomials used in the approximation.

We still need to find a matrix $Y$ so that we do have the approximations \eqref{qminus}, \eqref{qplus}.
For instance, if we \badbf{chose} $Y$ to be approximately the block matrix
\begin{equation}\label{yt}
 Y \approx
\begin{pmatrix}
-1 & 0 & \dots & 0 \\
0 & 0 & \dots & 0 \\
\vdots & & \ddots & \vdots \\
0 & 0 & \dots & +1
\end{pmatrix}
\end{equation}
one could take $q_\pm(X,Y) = \frac{Y^2 \pm Y}{2}$.

Unfortunately this choice of $Y$, while it does commute with $X$, is too far from being nilpotent to easily attain \eqref{ycon}.  In \cite{claude2026counterexample}, $Y$ is \goodbf{chosen} instead to be approximately
\begin{equation}\label{yt-better}
 Y \approx
\begin{pmatrix}
-T & 0 & \dots & 0 \\
0 & 0 & \dots & 0 \\
\vdots & & \ddots & \vdots \\
0 & 0 & \dots & +T
\end{pmatrix};
\end{equation}
the right-hand side is already nilpotent (of order $d$), and so it is reasonable to expect that one can perturb it to still be nilpotent (of order $D$) while obeying the other required properties such as \eqref{basis}.  But now we can't easily obtain the approximations \eqref{qminus}, \eqref{qplus}.  The best we can do instead is
$$
\frac{Y^2 - XY}{2} \approx
\begin{pmatrix}
T^2 & 0 & \dots & 0 \\
0 & 0 & \dots & 0 \\
\vdots & & \ddots & \vdots \\
0 & 0 & \dots & 0
\end{pmatrix}
$$
and
$$
\frac{Y^2 + XY}{2} \approx
\begin{pmatrix}
0 & 0 & \dots & 0 \\
0 & 0 & \dots & 0 \\
\vdots & & \ddots & \vdots \\
0 & 0 & \dots & T^2
\end{pmatrix}.
$$
This can still give us the desired approximation \eqref{approx}, but only if $p_\pm(z)$ are multiples of $z^2$.  This is not part of the definition of reach that we have been using; however, in \cite{claude2026counterexample}, this issue was dealt with simply by \emph{redefining} the notion of reach, replacing the entire polynomial ring $\C[z]$ with the ideal $z^2 \C[z]$ of multiples of $z^2$.  The remaining tasks are then

\begin{itemize}
\item[(A)] Adapt the previous machinery to replace the polynomial ring $\C[z]$ by the ideal $z^2 \C[z]$, and in particular reduce to the appropriate analogue of Problem \ref{toy} in this setting; and
\item[(B)]  Solve this analogue of Problem \ref{toy}.
\end{itemize}

We now present these two steps (which are independent of each other).

\section{Modifying the theory of reach}

We now perform step (A) of the above program, replacing $\C[z]$ systematically by $z^2 \C[z]$.  The main \goodbf{choice} to make here is to modify Definition \ref{quant-reach-def}:

\begin{definition}[Modified quantitative reach]\label{mod-quant-reach-def}
Let $(H,T)$ be a shift.  If $v,w \in H$, we define the \emph{modified reach} of $v$ to $w$ via $T$ by the formula
\begin{equation}\label{mod-qreach-def}
     \Reach_2(H, T,v,w) \coloneqq \sup \{ |\langle p(T)v, w \rangle| : p \in z^2 \C[z], \|p(T)\| \leq 1 \}.
\end{equation}
\end{definition}

\begin{remark} Modified reach is related to reach by the inequality $\Reach_2(H,T,v,w) \geq \|T\|^{-2} \Reach(H,T,T^2 v, w)$ for $T \neq 0$ (since $\|T^2 q(T)\| \leq \|T\|^2 \|q(T)\|$), but we will not make use of this fact here.  Note that this inequality cannot be reversed in general, since $\Reach_2(H,T,v,w)$ is invariant under rescaling $T$ by a non-zero scalar, while $\Reach(H,T,T^2 v,w)$ is not.
\end{remark}

Clearly
\begin{equation}\label{reach2-reach}
     \Reach_2(H,T,v,w) \leq \Reach(H,T,v,w)
\end{equation}
for all $v,w \in H$, so to prove Theorem \ref{reach-quant-thm} (and hence Theorem \ref{main-thm}) it would suffice to prove

\begin{theorem}[Modified quantitative reach suffices]  There exists a shift $(H,T)$ (of dimension larger than one) such that for all unit vectors $v,w \in H$,
\begin{equation}\label{mod-reach-suffices}
    \Reach_2(H,T,v,w) > 0.
\end{equation}
\end{theorem}

Now we need to adapt much of the preceding analysis of reach to modified reach.  The proof of the continuity properties \eqref{reach-1}, \eqref{reach-2} also applies for modified reach, as does the proof of Lemma \ref{lsc}.

With the proof of the block reachability lemma, we encounter a slight snag: if $v = \sum_{i=0}^{d-1} v_i T^i e$ has $i_0$ as the first index with $v_{i_0}$ non-zero, then the space $\{ p(T) v : p \in z^2 \C[z] \}$ is now spanned by $T^{i_0+2} e, T^{i_0+3} e, \dots, T^{d-1} e$, rather than $T^{i_0} e, T^{i_0+1} e, \dots, T^{d-1} e$ as in the original lemma.  To make the lemma work for $\Reach_2$, we thus need to require $V^+$ to not only annihilate $\mathrm{span}(T^j e, \dots, T^{d-1} e)^\perp$, but the larger space $\mathrm{span}(T^{j+1} e, \dots, T^{d-1} e)^\perp$.  So we strengthen the definition of a left/right pair:

\begin{definition}[Strong left/right pair]\label{strong-left-right}  Let $(H,T,e)$ be a block of some dimension $d$.  A \emph{strong left/right pair} for this block is a pair of linear operators $V^- \colon H \to H_-$, $V^+ \colon H \to H_+$ to some other Hilbert spaces $H_+$, $H_-$ such that $V^-$ annihilates $\mathrm{span}(T^j e, \dots, T^{d-1} e)$ and $V^+$ annihilates $\mathrm{span}(T^{j+1} e, \dots, T^{d-1} e)^\perp$ for some $0 \leq j < d$.  Equivalently, we have the inclusions
\begin{equation}\label{perpy-2}
\ker(V^+)^\perp \subset \mathrm{span}(T^{j+1} e, \dots, T^{d-1} e) \subset \mathrm{span}(T^j e, \dots, T^{d-1} e) \subset \ker(V^-).
\end{equation}
for some $0 \leq j < d$.
\end{definition}

\begin{example} The construction in Example \ref{pair} was shown to be a left/right pair when $i < j$; it will be a strong left/right pair if $i < j-1$.
\end{example}

By repeating the proof of Corollary \ref{cor-reach} we then have

\begin{corollary}[Modified uniform block reachability]\label{mod-cor-reach}  Let $(H,T,e)$ be a block with a strong left/right pair $V^-, V^+$.  Then one has
     $\Reach_2(H,T, v, w) \gg_{T, V^-, V^+, C, c} 1$
whenever $C, c > 0$ and $v,w \in H$ with $\| v\|, \|w\| \leq C$ and $\|V^- v\|, \|V^+ w\| \geq c$.
\end{corollary}

The proof of Proposition \ref{llb} can be adapted with no difficulty to the case of modified reach.  Thus, our objective reduces to constructing a sequence of blocks $(H_n, T_n, e_n)$, with dimension going to infinity, with isometric embeddings $\iota_n \colon H_n \to H_{n+1}$ and isometric algebra homomorphisms $\phi_n \colon B(H_n) \to B(H_{n+1})$, for which one has \eqref{epsn} for all $n$, with initial shift $T_0=0$ (so that we get $\|T_n\| < 2$ for all $n$), and for which we obtain a lower bound
$$ \Reach_2(H_n, T_n, v_n, w_n) \geq \mu$$
for all unit vectors $v,w \in H$ and sufficiently large $n$, where $\mu>0$ depends on $v,w$ and $v_n,w_n$ are the orthogonal projections of $v,w$ to $H_n$.

We set up each $H_n$ to be of the form $H_{n-1}^{D_n}$ for some $D_n$ depending on $\eps_1,\dots,\eps_n$, with the diagonal embedding \eqref{iota-embed}, the ampliation extension \eqref{ampl}, and the non-orthogonal projections \eqref{vnp-def}.  Then, as in \eqref{hnt}, we have the lower bound
$$ \Reach_2(H_n, T_n, v_n, w_n) \gg_{\eps_{\leq n}} 1$$
for sufficiently large $n$.

To conclude, we need to amplify this bound to
$$ \Reach_2(H_N, T_N, v_N, w_N) \gg_{\eps_{\leq n}} 1$$
for sufficiently large $n$ and $N \geq n$.  For this, we modify the notion of a random map:

\begin{definition}[Modified random maps]  Let $A,\delta > 0$.  A \emph{modified $(A,\delta)$-random map} from $(H',T')$ to $(H,T)$ is a random bounded linear operator $S \colon H' \to H$ taking values amongst a finite number of candidates $S_1,\dots,S_M$, such that for any $p_{S_1},\dots,p_{S_M} \in z^2 \C[z]$, the bound \eqref{ess} holds, and also there exists $p' \in z^2 \C[z]$ obeying \eqref{pps-t}.
\end{definition}

The proof of \eqref{sdel-better} goes through without changes to establish the bound
\begin{equation}\label{adel}
 (A + \delta) \Reach_2(H', T', v, w) \geq \E \Reach_2(H, T, S v, Sw) - \delta \|v\| \|w\|
\end{equation}
if $S \colon H' \to H$ is a modified $(A,\delta)$-random map and $v,w \in H'$.

As discussed previously, we consider the random map $S \colon H_{n+1} \to H_n$ for each $n$ defined to equal $V_{n+1}^-$ with probability $1/2$ and $V_{n+1}^+$ with probability $1/2$.  This obeys \eqref{ess} with $A=1$.  Suppose that we can arrange matters so that this map is a modified $(1, O_{\eps_{\leq n}}(\eps_{n+1}))$-random map.  Then by the obvious analogue of Lemma \ref{compose} for modified reach (which is proven in exactly the same fashion), we can compose such maps to obtain a modified $(1, O_{\eps_{\leq n}}(\eps_{n+1}))$-random map $S \colon H_N \to H_n$ for any $N \geq n$.  Applying \eqref{adel} for this choice of map, we conclude that
\begin{equation}\label{runt}
      (1 + O_{\eps_{\leq n}}(\eps_{n+1})) \Reach_2(H_N, T_N, v_N, w_N) \geq \E \Reach_2(H_n, T_n, S v_N, Sw_N) - O_{\eps_{\leq n}}(\eps_{n+1}).
\end{equation}
To proceed further, we use the fact that $v_{n-1}, w_{n-1}$ are preserved by all the projections $V_m^\pm$ for $m \geq n$, and so also preserved by $S$.  Thus we can write
$$ Sv_N = v_{n-1} + S(v_N-v_{n-1})$$
and similarly for $w_N, w_{n-1}$.  In particular, from \eqref{sv} we see that $Sv_N$ clusters around $v_{n-1}$:
$$ \E \| Sv_N - v_{n-1} \|^2 \leq \|v_N - v_{n-1}\|^2.$$
Thus by Chebyshev's inequality, we have
$$ \| Sv_N - v_{n-1} \| \ll \|v_N - v_{n-1}\|$$
with probability at least $3/4$ (say), and similarly
$$ \| Sw_N - w_{n-1} \| \ll \|w_N - w_{n-1}\|$$
with probability at least $3/4$.  Thus both bounds hold with probability at least $1/2$.  We can apply one more projection $V_n^\pm$ to conclude that
$$ \| V_n^- Sv_N - v_{n-1} \| \ll \|v_N - v_{n-1}\|; \quad \| V_n^+ Sw_N - w_{n-1} \| \ll \|w_N - w_{n-1}\|$$
with probability at least $1/2$.  As the $v_n, w_n$ are Cauchy sequences converging to unit vectors, we then have the bounds
$$ \| Sv_N \|, \|Sw_N\| \leq 2; \quad \|V_n^- S v_N \|, \|V_n^+ S w_N\| \geq \frac{1}{2}$$
(say) with probability at least $1/2$, if $n$ is large enough.  If the $V_n^-$, $V_n^+$ are a strong left/right pair for $(H_n, T_n, e_n)$, we can then apply Corollary \ref{mod-cor-reach} to conclude that
$$ \Reach_2(H_n, T_n, S v_N, S w_N) \gg_{\eps_{\leq n}} 1$$
with probability at least $1/2$.  Inserting this into \eqref{runt} (if the $\eps_n$ decay sufficiently fast), we conclude that
$$ \Reach_2(H_N, T_N, v_N, w_N) \gg_{\eps_{\leq n}} 1$$
as desired.

Collecting all the hypotheses needed to make the above argument work, we have thus reduced matters to establishing the following modification of Problem \ref{toy} (cf., \cite[Lemma 3.2]{claude2026counterexample}):

\begin{lemma}[Key step]\label{keystep}  Let $(H,T,e)$ be a block, and $\eps>0$ be a parameter.  Then there exists a block $(H^D, S, e')$ for some $D \geq 2$ obeying the following properties:
\begin{itemize}
     \item (Approximation) $S$ is close to $T \otimes 1$ in the sense of \eqref{st1}.
     \item (Left/right pair) The projection operators \eqref{vvdef} form a strong left/right pair for $(H^D, S, e')$.
     \item (Split) For any $p_-, p_+ \in z^2 \C[z]$ with $\|p_\pm(T)\| \leq 1$, there exists a polynomial $\tilde p \in z^2 \C[z]$ such that \eqref{approx} holds.
\end{itemize}
\end{lemma}

Indeed, using this lemma (with $\eps = \eps_{n+1}$) to iteratively construct $(H_{n+1}, T_{n+1}, e_{n+1})$ from $(H_n, T_n, e_n)$, gives all the properties assumed in the preceding argument.

\section{Solving the modified toy problem}

It remains to establish Lemma \ref{keystep}.  We follow the outline from Section \ref{eleventh}.  Namely, we take $X \coloneqq T \otimes 1$ and seek to find an operator (or matrix) $Y \in B(H^D)$ obeying the following properties:
\begin{itemize}
\item[(a)] One has the identities \eqref{ycon}.
\item[(b)] One has the approximation \eqref{yt-better}, and more specifically that
\begin{equation}\label{y-approx}
     \left\| Y
- \begin{pmatrix}
-T & 0 & \dots & 0 \\
0 & 0 & \dots & 0 \\
\vdots & & \ddots & \vdots \\
0 & 0 & \dots & +T
\end{pmatrix} \right\| \ll \eps.
\end{equation}
\item[(c)]  There is a vector $e' \in H^D$ obeying the properties \eqref{basis}.
\end{itemize}

We then define the operator $S$ as per \eqref{chain} for some $\eps'>0$, which is well-defined by the hypothesis \eqref{basis}.  The property \eqref{st1} will then follow if $\eps'$ is sufficiently small depending on $e', X, Y, \eps$.

By a slight modification of the discussion in Section \ref{eleventh}, we will be able to show that $V^-, V^+$ form a strong left/right pair if we can find $1 < k \leq D$ such that
\begin{itemize}
\item[(d)] The range of $Y^{D-k}$ is orthogonal to $H \otimes e_1$.
\item[(e)] $H \otimes e_D$ is annihilated by $Y^{k-1}$.
\end{itemize}

Now we look at the splitting property.  It will be convenient to introduce the notation $A \approx B$ for the operator norm bound $\|A-B\| \ll_T \eps$.  We write \eqref{y-approx} as
$$ Y \approx \begin{pmatrix}
-T & 0 & \dots & 0 \\
0 & 0 & \dots & 0 \\
\vdots & & \ddots & \vdots \\
0 & 0 & \dots & +T
\end{pmatrix}.$$
Then, using the operators $\frac{Y^2 \pm XY}{2}$ proposed in Section \ref{eleventh}, we have
$$ \frac{Y^2 - XY}{2} \approx \begin{pmatrix}
T^2 & 0 & \dots & 0 \\
0 & 0 & \dots & 0 \\
\vdots & & \ddots & \vdots \\
0 & 0 & \dots & 0
\end{pmatrix} $$
and hence by \eqref{st1}, \eqref{ycon}
$$ \frac{(\eps')^{-2} S^{2d} - (\eps')^{-1} S^{d+1}}{2} \approx \begin{pmatrix}
T^2 & 0 & \dots & 0 \\
0 & 0 & \dots & 0 \\
\vdots & & \ddots & \vdots \\
0 & 0 & \dots & 0
\end{pmatrix} $$
and similarly
$$ \frac{(\eps')^{-2} S^{2d} + (\eps')^{-1} S^{d+1}}{2} \approx \begin{pmatrix}
0 & 0 & \dots & 0 \\
0 & 0 & \dots & 0 \\
\vdots & & \ddots & \vdots \\
0 & 0 & \dots & T^2
\end{pmatrix} $$
Meanwhile, if $p_\pm \in z^2 \C[z]$ then $p_\pm(z) = z^2 q_\pm(z)$ for some $q_\pm \in \C[z]$.  Since the minimal polynomial of $T$ is $z^d$, for the purpose of establishing \eqref{approx} we can assume that the $p_\pm$ has degree less than $d$, so $q_\pm$ does also. From \eqref{st1}, \eqref{ptt} we have
$$ q_\pm(S) \approx
\begin{pmatrix}
q_\pm(T) & 0 & \dots & 0 \\
0 & q_\pm(T) & \dots & 0 \\
\vdots & & \ddots & \vdots \\
0 & 0 & \dots & q_\pm(T)
\end{pmatrix},$$
and thus
$$ \frac{(\eps')^{-2} S^{2d} - (\eps')^{-1} S^{d+1}}{2} q_-(S)
+ \frac{(\eps')^{-2} S^{2d} + (\eps')^{-1} S^{d+1}}{2} q_+(S)
\approx
\begin{pmatrix}
p_-(T) & 0 & \dots & 0 \\
0 & 0 & \dots & 0 \\
\vdots & & \ddots & \vdots \\
0 & 0 & \dots & p_+(T)
\end{pmatrix},$$
giving the desired approximation property \eqref{approx} (note that the polynomial of $S$ used here is certainly divisible by $S^2$).

The remaining tasks are to select $Y$ to obey the properties \eqref{ycon}, \eqref{y-approx}, \eqref{basis}, as well as (d), and (e) for a suitable $1 < k \leq D$.

We can use these properties to help inform and guide how we will choose $Y$:
\begin{itemize}
\item From \eqref{ycon}, $Y$ needs to commute with $X = T \otimes 1$.  This suggests that the entries of $Y$ (expressed as a block matrix) should lie in the commutative ring $\C[T]$ of polynomials in $T$.
\item From \eqref{y-approx} all the entries of the block matrix form of $Y$ should be of operator norm $O(\eps)$, except for the upper left and bottom right entries which should be close to $-T$ and $+T$ respectively.
\item The properties (d), (e) suggest that $Y$ should behave somewhat like the right shift \eqref{shift-block}, and $e'$ should live in $H \otimes e_1$.
\item The nilpotency property in \eqref{ycon} suggests that the diagonal entries of $Y$ should be nilpotent, for instance multiples of $T$.
\end{itemize}

Perhaps guided by such hints, in \cite{claude2026counterexample} the ansatz
\begin{equation}\label{ydef}
Y \coloneqq \begin{pmatrix}
u_1 T & 0 & \dots & 0 & 0 & 0 \\
\eps & u_2 T & \dots & 0 & 0 & 0 \\
\vdots & \vdots & \ddots & \vdots & \vdots & \vdots \\
0 & 0 & \dots & \eps & u_{D-1} T & 0\\
0 & 0 & \dots & 0 & \eps & u_D T
\end{pmatrix}
\end{equation}
for some complex numbers $u_1,\dots,u_D$
was \goodbf{chosen}, thus
\begin{equation}\label{yform}
      Y (v \otimes e_i) = u_i T v \otimes e_i + \eps v \otimes e_{i+1}
\end{equation}
for any $v \in H$ and $1 \leq i \leq D$, with the convention $e_{D+1}=0$.

We also \goodbf{choose} $e' = e \otimes e_1$.  To satisfy \eqref{y-approx}, we will \goodbf{choose}
\begin{equation}\label{u-1}
 u_1 = -1; u_D = 1
\end{equation}
and
\begin{equation}\label{u-middle}
 u_j = O(\eps) \text{ for } 2 \leq j \leq D-1.
\end{equation}
By construction, $Y$ will commute with $X$ and obey \eqref{y-approx}.  For any $0 \leq i < d$ and $0 \leq j < D$, an easy induction using \eqref{yform} shows that $X^i Y^j e'$ is equal to $\eps^j T^i e \otimes e_{j+1}$, together with components in $H \otimes e_1, \dots, H \otimes e_j$.  From this we see that we have the linear independence property \eqref{basis}.

Further iteration of \eqref{yform} reveals that for any $v \in H^D$, $Y^i v$ has $H \otimes e_1$ component in the range of $T^i$ for any $i$, so in particular the range of $Y^i$ is orthogonal to $H \otimes e_1$ whenever $i \geq d$.  In a similar vein, for any $v \in H$, $Y^i (v \otimes e_D) = T^i v \otimes e_D$, so $H \otimes e_D$ is in the kernel of $Y^d$.  We thus obtain the properties (d), (e) as soon as $D \geq 2d+1$.

The last remaining property to verify is the nilpotency property $Y^D=0$ from \eqref{ycon}.  There are several ways to try to establish this nilpotency; here we deviate slightly from the presentation in \cite{claude2026counterexample}, and \goodbf{choose} to proceed using the Cayley--Hamilton theorem.  If we view $Y$ as a $Dd \times Dd$ matrix with complex entries, the characteristic polynomial $\det(\lambda - Y)$ is easily calculated using \eqref{ydef} to be $\lambda^{Dd}$, but the Cayley--Hamilton theorem then only gives the weaker nilpotency claim $Y^{Dd} = 0$.  Instead, we will view $Y$ as a $D \times D$ \emph{block matrix} with entries in the commutative ring $\C[T]$; as is well-known, the Cayley--Hamilton theorem remains available for square matrices with entries in an arbitrary commutative ring (see, e.g., \cite[Chapter XIV, \S 3]{Lang2002}).  With this choice of base ring, the characteristic polynomial can now be seen using \eqref{ydef} to be
$$ \prod_{j=1}^D (\lambda - u_j T),$$
so by the Cayley--Hamilton theorem applied in the ring $\C[T]$, we obtain the identity
$$ \prod_{j=1}^D (Y - u_j X) = 0$$
(recall that $X = T \otimes 1$).
So if we make the hypothesis
\begin{equation}\label{poly-hyp}
     \prod_{j=1}^D (w - u_j z) = w^D + O(z^d)
\end{equation}
in the polynomial ring $\C[z,w]$ of two commuting variables, then since $X^d = 0$, we would conclude that $Y^D = 0$ as desired.  So it suffices to choose the coefficients $u_j$ to obey the identity \eqref{poly-hyp} while also obeying the constraints \eqref{u-1}, \eqref{u-middle} (cf., \cite[Lemma 3.1]{claude2026counterexample}).

By homogeneity we can normalize $w=1$, so we need to choose $u_1,\dots,u_D$ obeying \eqref{u-1}, \eqref{u-middle} and the condition
$$ \prod_{j=1}^D (1 - u_j z) = 1 + O(z^d).$$
This is a highly underdetermined problem (especially since we have the freedom to take $D$ to be large), so there are many ways to proceed here.
By \eqref{u-1}, we can factor the left-hand side as $(1-z^2) Q(z)$ where $Q(z) = \prod_{j=2}^{D-1} (1 - u_j z)$.  By the fundamental theorem of algebra, any polynomial $Q(z)$ of degree at most $D-2$ with constant term $1$ can be factorized in a fashion obeying \eqref{u-middle} (with the $u_j$ equal to the reciprocals of the roots of $Q$, padded out with zeroes if the degree of $Q$ is less than $D-2$) so long as it does not vanish on the disk $|z| \leq 1/\eps$.
So our task is to locate such a polynomial with
\begin{equation}\label{qz}
 (1-z^2) Q(z) = 1 + O(z^d).
\end{equation}
To keep $Q$ from vanishing in $|z| \leq 1/\eps$, it is instructive to take logarithms and write the previous identity as
$$ \log Q(z) = - \log (1-z^2) + O(z^d)$$
in the ring of formal power series.  It is then natural to introduce the Taylor approximation\footnote{In an earlier draft of this note, I made the incorrect \badbf{choice} of appealing to the Weierstrass approximation theorem to construct $Q$, after first introducing a smooth but non-polynomial initial candidate for this function.  However, the AI that I had tasked to proofread the note pointed out (correctly) that the Weierstrass approximation theorem does not apply for complex polynomials unless the function being approximated was already holomorphic, and suggested this Taylor approximation approach instead.}
$$ p(z) \coloneqq \sum_{1 \leq j < d/2} \frac{z^{2j}}{j}$$
of $-\log(1-z^2)$, truncated to terms of degree less than $d$.  Then the entire function $\exp(p(z))$ never vanishes, and agrees with $\exp(-\log(1-z^2)) = (1-z^2)^{-1}$ up to an error of $O(z^d)$; in particular, \eqref{qz} holds with $Q$ replaced by $\exp(p)$.  This function is bounded away from zero on the compact disk $|z| \leq 1/\eps$, and its Taylor series converges uniformly on this disk.  Hence, if we take $Q$ to be the Taylor polynomial of $\exp(p)$ of a sufficiently large degree $N \geq d$, then $Q$ obeys \eqref{qz} and does not vanish on the disk $|z| \leq 1/\eps$.  As we are free to take $D$ as large as we please, we can ensure that $D-2 \geq N$ while also obeying the prior constraint $D \geq 2d+1$.  This completes all the steps of the construction, and (finally!) gives a proof of Theorem \ref{main-thm}.

\begin{remark} There are several other constructions of the $u_j$ in the literature.  In \cite[Lemma 3.1]{claude2026counterexample} one takes $Q = g^\mu$ for a large integer $\mu$, where $g$ is the Taylor polynomial of degree $d-1$ of $(1-z^2)^{-1/\mu}$; the binomial series shows that the non-constant coefficients of $g$ are at most $1/\mu$ in magnitude, which keeps the zeroes of $g$ outside the disk $|z| \leq 1/\eps$ once $\mu$ is large.  (The construction given above may be viewed as a limiting case $\mu \to \infty$ of this one, since $(1-z^2)^{-1/\mu} = \exp(-\frac{1}{\mu} \log(1-z^2))$.)  A variant in \cite[Lemma 3.1]{Badea2026b} groups these zeroes into complex conjugate pairs, in order to obtain a version of the construction on real Hilbert spaces.  In \cite[Lemma 4.1]{Badea2026a} and \cite[Appendix A]{Nayak2026a}, the unwanted Taylor coefficients are instead removed one at a time: if $(1-z^2)P(z) = 1 + cz^k + O(z^{k+1})$, one multiplies $P$ by
$$ \left(1 - \frac{c}{m} z^k\right)^m = \prod_{\zeta^k=1} (1-\zeta a z)^m,$$
where $a^k = c/m$; for $m$ large, this is a product of factors $1-uz$ with $|u| \leq \eps$, and it removes the $z^k$ coefficient without affecting the lower order coefficients.  Finally, in a related construction of a positive operator on $L^2[0,1]$ with no non-trivial closed invariant subspaces, Tradacete \cite[Lemma 2.1]{Tradacete2026} uses a different coupling: for a nilpotent $t$ on $\C^d$ and $m = \max(2,d)$, he considers the cyclic companion-type operator
$$ B_\eta(v_0,\dots,v_{m-1}) \coloneqq (tv_0 + \eta t v_{m-1}, \eta v_0, \dots, \eta v_{m-2})$$
on $(\C^d)^m$, for which the Cayley--Hamilton theorem over $\C[t]$ gives the identity $B_\eta^m = X(B_\eta^{m-1} + \eta^m)$ with $X = \mathrm{diag}(t,\dots,t)$.  As $B_\eta$ is nilpotent, this lets one read off directly a polynomial $h_\eta$, divisible by $z^m$, with $h_\eta(B_\eta) = X$ and $h_\eta(t) = 0$.
\end{remark}

\bibliographystyle{amsplain}
\bibliography{main}

\end{document}